\documentclass[11pt,a4paper]{article}
\usepackage[margin=25mm,top=23mm,bottom=24mm,footskip=12mm]{geometry}
\usepackage[T1]{fontenc}
\usepackage{amsmath,amssymb,amsthm}
\usepackage{newtxtext,newtxmath}
\usepackage{tikz}
\usepackage{mathrsfs}
\DeclareFontFamily{U}{rsfs}{\skewchar\font127 }
\DeclareFontShape{U}{rsfs}{m}{n}{<-6.5>rsfs5 <6.5-8>rsfs7 <8->rsfs10}{}
\usetikzlibrary{arrows.meta,calc,shapes.geometric}
\usepackage{microtype}
\usepackage{float}
\usepackage[font=small,labelfont=bf,labelsep=period]{caption}
\usepackage[hidelinks,bookmarksnumbered]{hyperref}
\hypersetup{
 pdftitle={Pointwise convergence and maximal estimates for fractional Schrodinger means on the line},
 pdfauthor={Jiecheng Chen, Dashan Fan, Jinyu Jiang, Ziyao Liu, Dang Zheng},
 pdfsubject={Sharp regularity in Bessel potential spaces on the real line},
 pdfkeywords={Fractional Schrodinger means, maximal estimates, pointwise convergence},
 pdflang={en}
}
\numberwithin{equation}{section}
\allowdisplaybreaks[1]

\newtheoremstyle{knownstyle}
  {\topsep}{\topsep}{\itshape}{}{\bfseries}{}{0.5em}{#1\thmnote{ \textup{#3}}}
\theoremstyle{knownstyle}
\newtheorem*{known}{Theorem A}

\theoremstyle{plain}
\newtheorem{theorem}{Theorem}[section]
\newtheorem{lemma}[theorem]{Lemma}
\newtheorem{proposition}[theorem]{Proposition}
\theoremstyle{remark}
\newtheorem*{remark}{Remark}
\newcommand{\R}{\mathbb{R}}
\newcommand{\Z}{\mathbb{Z}}
\newcommand{\N}{\mathbb{N}}

\newcommand{\supp}{\operatorname{supp}}
\newcommand{\sgn}{\operatorname{sgn}}
\newcommand{\eps}{\varepsilon}
\newcommand{\dist}{\operatorname{dist}}
\newcommand{\diam}{\operatorname{diam}}

\newcommand{\ind}{\mathbf{1}}
\newcommand{\V}{V_\phi}

\newcommand{\br}{\mathcal B}

\definecolor{AxisInk}{HTML}{233349}
\definecolor{Edge}{HTML}{006567}
\definecolor{Inside}{HTML}{D6EFEB}
\definecolor{Outside}{HTML}{FBEFE7}
\definecolor{WeakInk}{HTML}{995000}
\definecolor{WeakMark}{HTML}{FFB01D}
\definecolor{FailInk}{HTML}{9E3926}
\definecolor{Guide}{HTML}{8997A5}

\begin{document}
\renewenvironment{abstract}
  {\small{\centering\bfseries\abstractname\par}\smallskip\noindent}
  {\par}

{\centering\LARGE\bfseries Pointwise convergence and maximal estimates for\\[3pt]
fractional Schr\"odinger means on the line\par}
\vspace{10pt}
\begingroup
\newcommand{\affmark}[1]{\hyperlink{aff-#1}{#1}}
\newcommand{\addressline}[2]{%
  \par\noindent\hangindent=1.8em
  \makebox[1.8em][r]{\hypertarget{aff-#1}{\textsuperscript{#1}}}\,#2\par}
\centering\large
Jiecheng Chen\textsuperscript{\affmark{1}}\hspace{1.6em}%
Dashan Fan\textsuperscript{\affmark{1},\affmark{2}}\hspace{1.6em}%
Jinyu Jiang\textsuperscript{\affmark{1},\affmark{*}}\hspace{1.6em}%
Ziyao Liu\textsuperscript{\affmark{3}}\hspace{1.6em}%
Dang Zheng\footnote[1]{%
  \hypertarget{aff-1}{}\,School of Mathematical Sciences, Zhejiang Normal University, Jinhua 321004, China.
  \addressline{2}{Department of Mathematical Sciences, University of Wisconsin--Milwaukee, Milwaukee, WI 53211, USA.}
  \addressline{3}{General Education College (Department of Military and Physical Education), Jinhua University of Vocational Technology, Jinhua 321017, Zhejiang, China.}
  \addressline{*}{\textit{Corresponding author.} Jinyu Jiang, \href{mailto:jyjiang@zjnu.edu.cn}{\texttt{jyjiang@zjnu.edu.cn}}.}
  \noindent\hspace*{1.8em}\,\begin{tabular}{@{}l@{\enspace}l@{\qquad}l@{\enspace}l@{}}
    J.~Chen & \href{mailto:jcchen@zjnu.edu.cn}{\texttt{jcchen@zjnu.edu.cn}} &
    Z.~Liu & \href{mailto:zyliu0604@163.com}{\texttt{zyliu0604@163.com}}\\
    D.~Fan & \href{mailto:fan@uwm.edu}{\texttt{fan@uwm.edu}} &
    D.~Zheng & \href{mailto:202520500542@zjnu.edu.cn}{\texttt{202520500542@zjnu.edu.cn}}
  \end{tabular}}\par
\endgroup
\vspace{8pt}

\begin{abstract}
Let $0<\alpha<1$. We characterize almost everywhere
convergence of $e^{it|D|^\alpha}f$ to $f$ on the line for all $f\in L_s^p$.
The sharp condition is $s>\alpha/2$ for $p=1$, $s\geqslant\alpha/(2p)$ for
$1<p<3$, and $s>\alpha/6$ for $3\leqslant p\leqslant\infty$.
The $L^p$ maximal inequality has the same range for $p\leqslant3$.
For $3<p<\infty$ it holds exactly when $s\geqslant\alpha(1/2-1/p)$, and for $p=\infty$ exactly when $s>\alpha/2$.
\end{abstract}

\smallskip
{\footnotesize
\par}

\section{Introduction}

Let $0<\alpha<1$. For $f\in\mathscr S(\R)$ we put
\begin{equation}\label{eq:op}
 U_tf(x)=\frac{1}{2\pi}\int_\R e^{i(x\xi+t|\xi|^\alpha)}\widehat f(\xi)\,d\xi,
 \qquad
 \widehat f(\xi)=\int_\R e^{-ix\xi}f(x)\,dx .
\end{equation}
For $D=-i\partial_x$ and $J=(1+D^2)^{1/2}$, write
\[
 L_s^p(\R)=J^{-s}L^p(\R),\qquad
 \|f\|_{L_s^p}=\|J^sf\|_p,\qquad H^s(\R)=L_s^2(\R).
\]
For $1\leqslant p\leqslant\infty$ we determine the orders $s$ for which every
$f\in L_s^p(\R)$ satisfies
\begin{equation}\label{eq:ae}
 \lim_{t\to0}U_tf(x)=f(x)\qquad\text{for almost every }x\in\R.
\end{equation}

Carleson's theorem \cite{Car} gives almost everywhere convergence for
the quadratic phase on the line when $s=1/4$ and $p=2$. Dahlberg and
Kenig \cite{DK} showed that this order is sharp. For $\alpha>1$ the
same one-dimensional threshold holds by Sj\"olin \cite{Sjo}.
In higher dimensions the early results of Sj\"olin and Vega
\cite{Sjo,Vega} give convergence for the quadratic phase when $s>1/2$.
Bourgain's example \cite{B} and the estimates of Du, Guth and Li
\cite{DGL} and Du and Zhang \cite{DZ} identify the critical order
$n/(2n+2)$. Two preprints of OpenAI \cite{OA2,OA3} treat equality
using Gaussian regularization. For the planar problem with $\alpha>1$,
Cho and Ko \cite{CK} proved convergence for $s>1/3$.

On the line the dependence on $p$ is already significant for the
quadratic phase. Pan, Sun and Tan \cite[Theorem~1.3]{PST} proved the
local $L^p$ maximal bound at $s=1/(2p)$ for $1\leqslant p\leqslant2$.
For $\alpha>1$ and $p>4$, Rogers and Seeger \cite{RS} obtained the
global bound at $s=\alpha(1/2-1/p)$.

For $0<\alpha<1$ the group velocity tends to zero at high frequencies.
A packet centered at $N$ with bandwidth $N^{1-\alpha/2}$ has spatial
width $N^{\alpha/2-1}$. The quadratic phase variation across the band
is bounded for $|t|\leqslant1$, while the center travels a distance of
order $N^{\alpha-1}$. Thus one can observe the entire motion in a fixed
interval. A different example focuses a packet of width $N^{\alpha-1}$
to width $N^{-1}$ at a prescribed time.

Cowling's argument \cite{Cow} gives convergence
for $s>\alpha/2$ in the $L^2$ scale. On the line Walther
\cite{W95,W02} obtained the global maximal bound for $s>\alpha/4$ and
local failure for $s<\alpha/4$. His radial estimates \cite{W12} give
the same strict ranges in higher dimensions. For rates and divergence
sets see Wang and Zhao \cite{WZ}, Cho and Shiraki \cite{CS} and
Dewan \cite{Dew}. For convergence along sequences of times see
Dimou and Seeger \cite{DS} and Cho, Ko, Koh and Lee \cite{CKKL}.
Dimou and Seeger proved the maximal bound on a single annulus at
$s=\alpha/4$. Chen, Fan and Liu~\cite{CFL} used conditional entropy to obtain
convergence for every $f\in H^{\alpha/4}(\R)$.

\begin{known}[{\cite[Theorems~1.1 and~1.2]{CFL}}]
If $0<\alpha<1$, $T>0$ and $f\in\mathscr S(\R)$, then
\[
 \Big\|\sup_{0<|t|<T}|U_tf-f|\Big\|_{2,\infty}
 \leqslant C_\alpha T^{1/4}\big\||D|^{\alpha/4}f\big\|_2.
\]
For each $f\in H^{\alpha/4}(\R)$ there is a representative of $U_tf$
continuous in $t$ for almost every $x$ and satisfying \eqref{eq:ae}.
\end{known}

We use the maximal function
\[
 \mathcal M f(x)=\sup_{|t|\leqslant1}|U_tf(x)|
\]
and, for $1\leqslant p<\infty$, the weak norm
\[
 \|h\|_{p,\infty}=\sup_{\lambda>0}\lambda|\{x:|h(x)|>\lambda\}|^{1/p}.
\]
We test maximal estimates on $\mathscr S(\R)$. For $f\in L_s^p$, $s\geqslant0$,
a representative must satisfy at each fixed $t$
\[
 \langle U_tf,\varphi\rangle
 =\langle J^sf,J^{-s}U_{-t}\varphi\rangle,\qquad
 \langle g,h\rangle=\int_\R g\overline h,\qquad \varphi\in\mathscr S(\R).
\]
On $L^2$ we use the unitary extension.

\begin{theorem}\label{th:ae}
Let $0<\alpha<1$, $1\leqslant p\leqslant\infty$ and $s\geqslant0$.
Almost everywhere convergence \eqref{eq:ae} holds for all
$f\in L_s^p(\R)$ if and only if
\begin{equation}\label{eq:ae-range}
 \begin{cases}
 s>\alpha/2,&p=1,\\
 s\geqslant\alpha/(2p),&1<p<3,\\
 s>\alpha/6,&3\leqslant p\leqslant\infty .
 \end{cases}
\end{equation}
In this range smooth dyadic frequency cutoffs give, for almost every $x$,
a representative continuous in $t$ on $[-1,1]$, with convergence uniform
in $t$. Outside this range there is a real
$f\in L_s^p\cap L^2$ for which
\begin{equation}\label{eq:div}
 \limsup_{\substack{t\downarrow0\\ t\in\mathbb Q}} |U_tf(x)|=\infty
 \quad\text{for almost every }x\in\R.
\end{equation}
\end{theorem}

\begin{theorem}\label{th:max}
Let $0<\alpha<1$, $1\leqslant p\leqslant\infty$ and $s\geqslant0$. The estimate
\begin{equation}\label{eq:max}
 \|\mathcal M f\|_p\leqslant C_{\alpha,p,s}\|J^s f\|_p
\end{equation}
holds if and only if
\begin{equation}\label{eq:max-range}
 \begin{cases}
 s>\alpha/2,&p=1\ \text{or}\ p=\infty,\\
 s\geqslant\alpha/(2p),&1<p<3,\\
 s>\alpha/6,&p=3,\\
 s\geqslant\alpha(1/2-1/p),&3<p<\infty.
 \end{cases}
\end{equation}
The same conditions characterize the bound into $L^p(I)$ for any fixed
nonempty bounded open interval $I$ and, when $p<\infty$, the bounds into
$L^{p,\infty}(\R)$ and $L^{p,\infty}(I)$.
\end{theorem}

\begin{remark}
At $p=2$ and $s=\alpha/4$, the estimate of Chen, Fan and Liu~\cite{CFL} gives a weak
$L^2$ bound for $\mathcal M$. Theorem~\ref{th:max} strengthens this to a strong $L^2$ bound.
\end{remark}

Both theorems remain valid for $0<t<1$. For
\[
 3<p<\infty\qquad\text{and}\qquad
 \alpha/6<s<\alpha(1/2-1/p),
\]
almost everywhere convergence holds,
whereas the local weak $L^p$ maximal estimate fails.

\begin{figure}[H]
\centering
\begin{tikzpicture}[x=12.6cm,y=10.2cm,>=Stealth,
 text=AxisInk,line cap=round,line join=round,
 guide/.style={draw=Guide,line width=.4pt,dash pattern=on 3pt off 2pt}]
 \coordinate (P) at ({1/3},{1/6});
 \coordinate (A) at (1,.5);
 \fill[Outside] (0,0) rectangle (1,.58);
 \fill[WeakMark!25] (0,.5)--(P)--(0,{1/6})--cycle;
 \fill[Inside] (0,.5)--(P)--(A)--(1,.58)--(0,.58)--cycle;
 \draw[guide] (0,.58)--(1,.58)--(1,0);
 \draw[guide] (0,.5)--(1,.5);
 \draw[guide] (0,.25)--(.5,.25)--(.5,0);
 \draw[guide] (P)--({1/3},0);
 \draw[AxisInk,->,line width=.7pt] (0,0)--(1.045,0) node[right] {$1/p$};
 \draw[AxisInk,->,line width=.7pt] (0,0)--(0,.635) node[above] {$s/\alpha$};
 \node[below left] at (0,0) {$0$};
 \foreach \x/\lab in {{1/3}/{1/3},.5/{1/2},1/{1}}{
  \draw (\x,0)--++(0,-.008) node[below=2pt] {$\lab$};}
 \foreach \y/\lab in {{1/6}/{1/6},.25/{1/4},.5/{1/2}}{
  \draw (0,\y)--++(-.006,0) node[left=2pt] {$\lab$};}
 \draw[Edge,line width=1.25pt] (0,.5)--(P)--(A);
 \draw[FailInk,line width=1.15pt,dashed] (0,{1/6})--(P);
 \draw[WeakInk,line width=1pt] (0,{1/6})--(0,.5);
 \node[Edge,font=\bfseries] at (.45,.436) {Strong maximal estimate};
 \node[WeakInk,font=\small\bfseries,align=center] at (.090,.296)
    {Convergence\\only};
 \node[FailInk,font=\bfseries] at (.71,.111) {Divergence possible};
 \node[Edge,rotate=-39] at (.192,.365) {$\tfrac12-1/p$};
 \node[Edge,rotate=22] at (.732,.415) {$1/(2p)$};
 \fill[Edge] (.5,.25) circle[radius=2.65pt];
 \foreach \p in {P,A}\draw[FailInk,fill=white,line width=1.25pt] (\p) circle[radius=3.1pt];
 \foreach \y in {.5,{1/6}}\draw[FailInk,fill=white,line width=1.25pt] (0,\y) circle[radius=3.1pt];
\end{tikzpicture}
\caption{Here $1/\infty=0$. The strong maximal estimate holds along the solid sloping lines
and fails at the open circles. The solid vertical segment denotes convergence alone.
Divergence is possible along the red dashed segment.
The solid dot marks $p=2$, where Chen, Fan and Liu~\cite{CFL} proved the weak $L^2$ maximal estimate.}
\label{fig:range}
\end{figure}
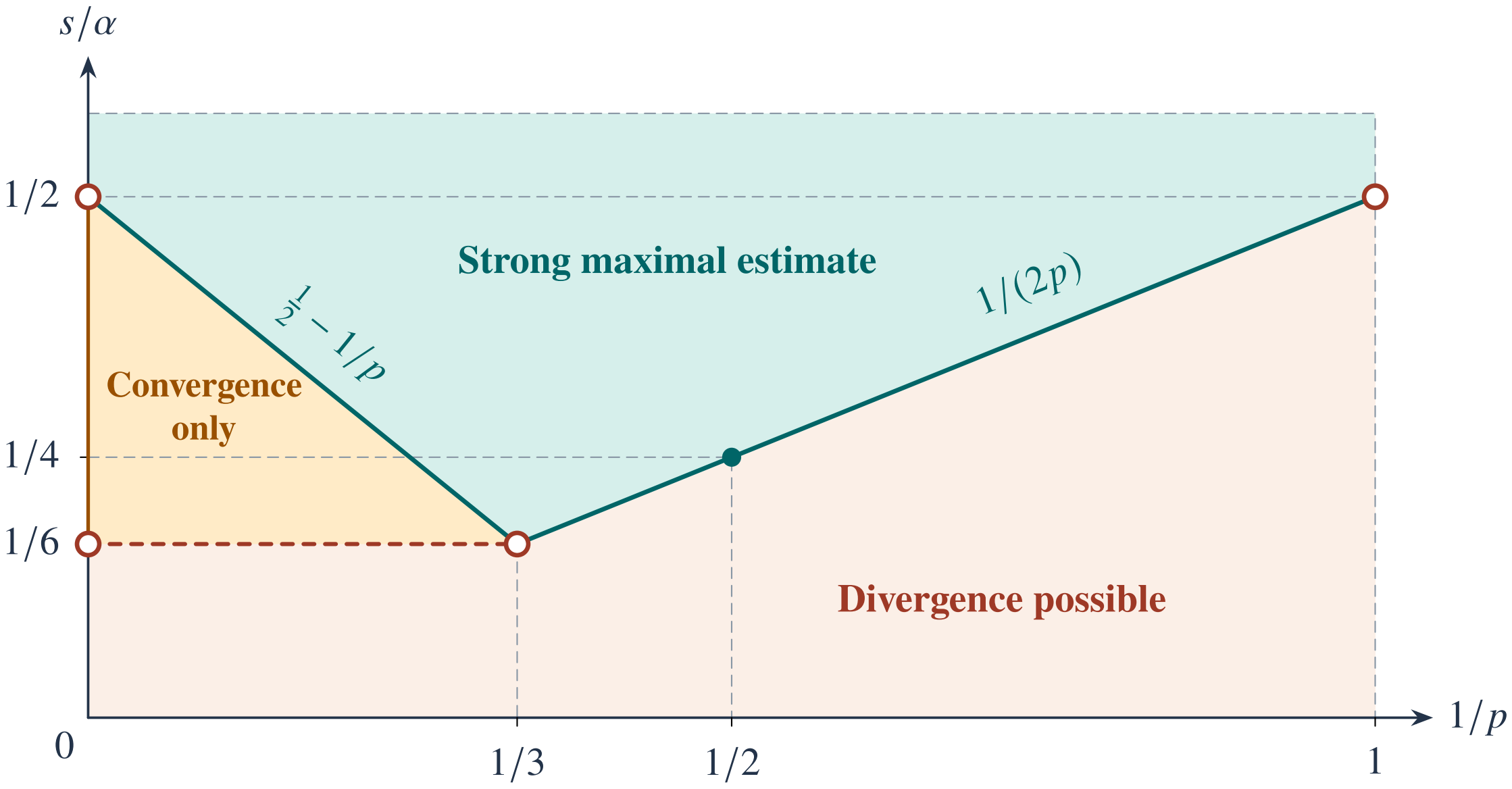

In Section~\ref{sec:cubic} we prove Proposition~\ref{th:main} using the
two-ends estimate of Wang and Wu \cite[Theorem~1.5]{WW} and parabolic
decoupling \cite{BD}. Sections~\ref{subsec:suff} and~\ref{subsec:nec}
prove sufficiency and necessity in Theorem~\ref{th:max}, respectively.
Section~\ref{sec:ae} deduces Theorem~\ref{th:ae} by density and localization,
using the counterexamples of Section~\ref{subsec:nec} for necessity.

Throughout the paper $\langle\xi\rangle=(1+\xi^2)^{1/2}$. We write
$A\lesssim B$ for $A\leqslant CB$ and $A\asymp B$ for two such inequalities.
Constants may depend on $\alpha$, fixed exponents, cutoffs and the
specified phase bounds. They are independent of the input, time
selection and number of frequency bands unless indicated otherwise.

\section{Some lemmas}\label{sec:cubic}

\begin{proposition}\label{th:main}
Let $\chi\in C_c^\infty(\{\xi:1/2\leqslant|\xi|\leqslant2\})$, $R\geqslant2$ and $\eps>0$.
Then
\begin{equation}\label{eq:main}
 \left\|\sup_{|t|\leqslant R}|U_t\chi(D)g|\right\|_3
 \leqslant C_{\eps,\alpha,\chi} R^{1/6+\eps}\|g\|_3 .
\end{equation}
For $\chi\not\equiv0$ the operator norm on the left is at least
$c_{\alpha,\chi}R^{1/6}$. In particular, summing the upper bounds gives
\begin{equation}\label{eq:full}
 \|\mathcal M f\|_3\leqslant C_{\alpha,s}\|J^s f\|_3,\qquad s>\alpha/6.
\end{equation}
\end{proposition}

Let $G\in L^2(\R)$, and write
\[
 \V G(x,t)=\frac1{2\pi}\int e^{i(x\xi+t\phi(\xi))}\widehat G(\xi)\,d\xi ,
 \qquad \supp\widehat G\subset[-a,a],\quad 1<a<5/4 .
\]
We assume that $\phi$ is real and smooth on $[-3,3]$,
$|\phi''|\geqslant c>0$ and $|\phi^{(j)}|\leqslant C_j$ for $j\geqslant0$.
Take $C_0\geqslant9C_2/2$ and $C_1\geqslant3C_2$. The same bounds hold for
\[
 \phi_{\nu,S}(\xi)=S^2\big[\phi(\nu+\xi/S)-\phi(\nu)-\phi'(\nu)\xi/S\big],
 \qquad S\geqslant1,\quad |\nu|+3/S\leqslant3,
\]
by Taylor's formula and $\phi_{\nu,S}^{(j)}=S^{2-j}\phi^{(j)}(\nu+\cdot/S)$ for $j\geqslant2$.

Let $K\geqslant2$ and let $\mu$ be a positive Borel measure on $\R^2$ with
\begin{equation}\label{eq:linear}
 \mu(Q)\leqslant\ell(Q)\qquad\text{for every axis-parallel square of side }\ell(Q)\geqslant1.
\end{equation}
Fix a half-open square $Q_0$ of side $K^2$ with sides parallel to the axes.
We center its time interval at zero, since $G\mapsto e^{it_0\phi(D)}G$ is unitary on $L^2$.
For $\gamma>0$, $0<b<1$ and constants $C'_j$, the \emph{broad set} $\Omega$
consists of the points $z=(x,t)\in Q_0$ satisfying
\begin{equation}\label{eq:broad}
 |\V m(D)G(z)|\leqslant r^\gamma|\V G(z)|,\qquad
 \supp m\subset I,\quad K^{-1}\leqslant r=|I|\leqslant K^{-b},
\end{equation}
for all smooth multipliers satisfying
\[
 \|m^{(j)}\|_\infty\leqslant C'_jK^j,\qquad
 \|m^{(j+1)}\|_1\leqslant C'_jK^j,\qquad j\geqslant0 .
\]
Each test defines a relatively closed subset of $Q_0$, hence so does $\Omega$.

\begin{proposition}\label{th:core}
Let $D>0$, $1<a<5/4$ and $\gamma_*>0$. There exist
$0<\gamma\leqslant\gamma_*$, $0<b<1$ and constants $C'_j$ such that
\begin{equation}\label{eq:BD}
 \|\V G\|_{L^3(\Omega,d\mu)}^2\lesssim K^D\|G\|_2^2
\end{equation}
uniformly in $K,Q_0,\mu,G$ and in $\phi$ with the given bounds.
\end{proposition}

We reduce Proposition~\ref{th:core} to a level set estimate. Write $\br(D)$ for the assertion of the proposition.
For finitely many choices of the tests, taking the largest $\gamma,C'_j$
and the smallest $b$ imposes all the tests at once.

Normalize $\|G\|_2=1$. The bounds $\|\V G\|_\infty\lesssim1$ and $\mu(Q_0)\leqslant K^2$
give $\br(2)$. Fix $0<D_0<1/10$. For some $0<c_0<D_0/2$ independent of $D$ we prove
\begin{equation}\label{eq:step}
 \br(D)\ \Longrightarrow\ \br(D-c_0)\qquad(D_0\leqslant D\leqslant2).
\end{equation}
It suffices to treat large $K$. For dyadic $\lambda>0$ write
\[
 E_0=\{z\in\Omega:\lambda\leqslant|\V G(z)|<2\lambda\},\qquad M=\mu(E_0).
\]
Our goal is
\begin{equation}\label{eq:target}
 \lambda^2M^{2/3}\lesssim K^{D-2c_0}\qquad (\lambda,M\geqslant K^{-5}).
\end{equation}
Indeed, summing first over $\lambda<K^{-5}$, then $M<K^{-5}$ and finally
the remaining $O(\log(2K))$ levels gives
\[
 \int_{\Omega}|\V G|^3\,d\mu
 \lesssim K^2K^{-15}+K^{-5}\sum_{\lambda\lesssim1}\lambda^3
           +\log(2K)K^{3(D-2c_0)/2}\lesssim K^{3(D-c_0)/2}.
\]
We use $\lesssim_*,\gtrsim_*$ to allow fixed powers of $\log(2K)$.

We use the following consequence of Wang and Wu \cite[Theorem~1.5]{WW}
in Lemma~\ref{lem:root} and Proposition~\ref{pr:remove}
(cf.\ Demeter and O'Regan \cite[Theorem~2.4]{DO}).

\begin{lemma}\label{lem:twoends}
Let $\sigma$ be a positive Borel measure carried by a set $P$ in the unit square, with
$\sigma(B(y,r))\leqslant Cr^d$ for $\delta\leqslant r\leqslant1$, where
$0<\delta\leqslant1$, $0<d<2$. Put $d_*=\min(d,2-d)$ and fix $0<\eta<1/4$.
Each label determines $(v,b)$ with $|v|\lesssim1$. Suppose at each $z=(x,t)\in P$
we choose $u_z\geqslant u\geqslant1$ labels with $10\delta$-separated slopes satisfying
\[
 \begin{aligned}
 |x-tv-b|&\leqslant F\delta,\qquad F\geqslant1,\\
 \#\{v\in I\}&\leqslant\min\{B(r/\delta)^{d_*},u_z\delta^{-\eta^3}r^\eta\},
 \quad\delta\leqslant r=|I|\leqslant1 .
 \end{aligned}
\]
Then the union $\mathcal T$ of the chosen labels satisfies
\begin{equation}\label{eq:DO}
 F\#\mathcal T\gtrsim_{\eta,d}
 \delta^{2\eta-d/2}B^{-1/2}u^{3/2}\sigma(P)/C .
\end{equation}
\end{lemma}

\begin{proof}
Translate $P$ into $[0,1]\times[-1,0]$ and adjust the intercepts accordingly.
For small $\delta$, order the dyadic squares $Q$ of side in $[\delta,2\delta)$
so that the descendants of each ancestor are consecutive.
Assign consecutive half-open intervals $J_Q$ starting at zero, with
\[
 |J_Q|=\frac{\sigma(Q)}{10C\delta^d}\leqslant \frac{2^d}{10}<1.
\]
Whenever $J_Q\cap\Z\ne\varnothing$ take one point of $P\cap Q$.
Keep the largest of the nine classes of grid indices modulo three.
The surviving points $\mathcal P$ are $\delta$-separated and for each
dyadic ancestor $Q'$ of side $r$,
\[
 \#\mathcal P\geqslant\frac{\sigma(P)}{90C\delta^d},\qquad
 \#(\mathcal P\cap Q')\leqslant 1+\frac{\sigma(Q')}{10C\delta^d}
 \lesssim(r/\delta)^d .
\]
The same upper bound holds for balls by covering.

Choose a fixed $0<s<1$ so that the following disks lie in $B(0,1)$.
With $\Delta=s\delta$ take the dual lines and shadings
\[
 \ell_z=\{(w,sx-tw):w\in\R\},\qquad
 Y_z=\bigcup_v B((sv,sx-tsv),\Delta),\qquad |Y_z|=\pi u_z\Delta^2 .
\]
The dual points $(-t,sx)$ form a $\Delta$-separated Katz--Tao $(\Delta,d)$-set
by the preceding count and \cite[Definitions~2.4 and~2.5]{WW}.
The interval bounds on $v$ give the same bounds on $sv$ at scale $\Delta$
up to fixed factors, by covering intervals of length $>s$ by $O_s(1)$ intervals of length $s$.
A disk meeting $B(y,r)$ has $|sv-y_1|\leqslant2r$ for $r\geqslant\Delta$.
For a $\Delta\times\Delta^\eta$ rectangle $P'$ the corresponding $sv$
lie in an interval of length $O(\Delta^\eta)$. Thus
\[
 \sup_{z,y,\Delta\leqslant r\leqslant1}
 (\Delta/r)^{d_*}\frac{|B(y,r)\cap Y_z|}{\Delta^2}\lesssim B,\qquad
 \frac{|Y_z\cap P'|}{|Y_z|}\lesssim\Delta^{\eta^2-\eta^3}\leqslant\Delta^{\eta^2/2}
\]
for small $\Delta$, as required by \cite[Definitions~1.4 and~1.2]{WW}.
All disks for one label lie in a $2\Delta\times 2(F+1)\Delta$ rectangle
about $(sv,sb)$. By \cite[Theorem~1.5]{WW} with line exponent $d$, shading exponent $d_*$,
$\eps=\eps_1=\eta$, $\eps_2=\eta^2/2$ and density $u\Delta$,
\[
 F\Delta^2\#\mathcal T\gtrsim\left|\bigcup_zY_z\right|
 \gtrsim_{\eta,d}\Delta^{\eta+d\eta/2}(u\Delta)^{1/2}\Delta^{(d-1)/2}
 B^{-1/2}u\Delta^2\frac{\sigma(P)}{C\delta^d}.
\]
The net exponent is $\eta(1+d/2)-d/2\leqslant 2\eta-d/2$, proving \eqref{eq:DO}. For $\delta\gtrsim1$ use
$u+\sigma(P)/C\lesssim1$ and $B\geqslant1$ when $P\ne\varnothing$.
\end{proof}

Choose $m\in\N$ with $h=3/(2m)<\delta_0/10$, where $\delta_0=D_0/100$, and set
\[
 0<\eta_0<\min(h/20,\delta_0/40),\quad
 0<\tau<\min(\eta_0^3,\delta_0)/100,\quad
 \zeta=\tau/100,\quad b_j=(\zeta/10)^{m-j}.
\]
Use half-open $L$-adic subdivisions of $Q_0$ and $[-2,2)$, where $L$
is a large power of two fixed in Lemma~\ref{lem:six}. Level $A$ has square
side $K^2/A$ and interval length $4/A$, for powers $1\leqslant A\leqslant
H_{\max}=L^{\lfloor\log_L K\rfloor}$ of $L$.

\begin{lemma}\label{lem:choose}
For some $E\subset E_0$ with $\mu(E)\gtrsim M/\log(2K)$, level
$K^{b_0}/L\leqslant H\leqslant K$ and $d=jh$, $0\leqslant j\leqslant m$,
every square $Q_l$ of side $l$ satisfies
\begin{equation}\label{eq:profile}
 \mu(E\cap Q_l)\lesssim MH^\zeta(l/K^2)^d,\qquad K\leqslant l\leqslant K^2.
\end{equation}
If $d<3/2$, at most $H^{d+h}$ grid squares of side $W=K^2/H$ meet $E$.
If $d=3/2$, then $H=H_{\max}$.
\end{lemma}

\begin{proof}
Write $Q_A(z)$ for the level $A$ square containing $z$. To each $z\in E_0$
assign the lexicographically first $(j,H)$ satisfying
\[
 0\leqslant j<m,\qquad K^{b_j}\leqslant H\leqslant K,\qquad
 \mu(E_0\cap Q_H(z))\geqslant MH^{-(j+1)h},
\]
defaulting to $(m,H_{\max})$. Let $E$ be a class of greatest mass among these
$O(\log(2K))$ choices. For $j<m$ each occupied square has $E_0$-mass at least
$MH^{-d-h}$, giving the count. If $j>0$ the choice excludes $j-1$, whence
\[
 \frac{\mu(E_0\cap Q_A(z))}{M}A^d\leqslant
 \begin{cases}
 1,& A\geqslant K^{b_{j-1}},\\
 K^{d\zeta b_j/10}\leqslant(LH)^\zeta,& A<K^{b_{j-1}} .
 \end{cases}
\]
For $j=0$ use $\mu(E)\leqslant M$. Cover $Q_l\cap Q_0$ by at most four grid squares
of side in $[l,Ll)$ to obtain \eqref{eq:profile}.
\end{proof}

For $d>0$ put $\beta=d/3$, $\Lambda=H^{-2\beta+\delta_0}$. On the frequency
tree down to level $H$, distribute masses $e_\nu\geqslant0$ at
$\nu\in H^{-1}\Z\cap[-2,2)$ and compute upwards
\begin{equation}\label{eq:tree}
 N_I=\begin{cases}
 \sum_{\nu\in I}e_\nu,&A=H,\\
 \sum_{J\text{ child of }I}W_J,&A<H,
 \end{cases}
 \qquad W_I=\min\{N_I,\Lambda A^{-\beta}\},\qquad A=A_I=4/|I|.
\end{equation}
At each $I$ with $N_I>0$ multiply the current masses there by $W_I/N_I$.
The final masses $a_\nu\leqslant e_\nu$ satisfy
\begin{equation}\label{eq:flow}
 \sum_\nu a_\nu=W_{\rm root},\qquad
 \sum_{\nu\in I}a_\nu\leqslant W_I\leqslant\Lambda A^{-\beta}.
\end{equation}

\begin{lemma}\label{lem:root}
Let $0<\omega<\tau/100$. To tubes $T$ of slope $-\phi'(\nu_T)$ and intercept
$y_T$ assign $p_T\geqslant0$ with $\sum_Tp_T\lesssim1$. Assume intercept
separation $\gtrsim W$ for each center. If the $e_\nu$ are measurable on $E$ with
\[
 e_\nu(z)\leqslant
 \sum_{\substack{\nu_T=\nu\\ |x+t\phi'(\nu)-y_T|\lesssim H^\omega W}}
 p_T+O(H^{-20}),\qquad z=(x,t),
\]
then outside a set of measure $o(M/\log(2K))$,
\begin{equation}\label{eq:root}
 W_{\rm root}(z)\leqslant\Lambda H^{-\tau}.
\end{equation}
\end{lemma}

\begin{proof}
If \eqref{eq:root} fails on mass $\geqslant M/\log^2(2K)$, then on this set
\[
 \sum_{a_\nu\geqslant H^{-10}}a_\nu
 \geqslant W_{\rm root}-O(H^{-9})\gtrsim\Lambda H^{-\tau}
\]
by \eqref{eq:flow}. At each point take the dyadic size class of largest sum.
Fixing its size and dyadic count costs $O(\log^2(2K))$ in mass. On a set of
mass $\gtrsim_* M$ the selected centers $\mathcal V_z$ satisfy
\[
 u\leqslant\#\mathcal V_z<2u,\qquad a_\nu\asymp a_1\gtrsim H^{-10},\qquad
 ua_1\gtrsim_*\Lambda H^{-\tau}.
\]
Select a heaviest contributing tube at each center. By intercept separation
there are $O(H^\omega)$ candidates, so for the union $\mathcal T$ of these tubes,
\[
 a_1\lesssim e_\nu\lesssim H^\omega p_T+H^{-20}
 \quad\Longrightarrow\quad
 \#\mathcal T\lesssim H^\omega a_1^{-1}\sum_T p_T\lesssim H^\omega/a_1 .
\]

Normalize $Q_0$ to side one and take $\delta$ a sufficiently small constant
times $H^{-1}$. For the restricted measure, \eqref{eq:profile} gives
$C\lesssim MH^\zeta$ in \eqref{eq:DO}, using side $K$ at the lower end
if needed. The slopes are $10\delta$-separated since $\nu\mapsto-\phi'(\nu)$
is bi-Lipschitz. An interval of slopes of length $r\geqslant\delta$
comes from an interval $J$ of length $O(r)$. Covering at a comparable
tree level gives by \eqref{eq:flow}
\[
 a_1\#(\mathcal V_z\cap J)\lesssim\sum_{\nu\in J} a_\nu
 \lesssim_L\Lambda r^\beta\lesssim_*ua_1H^\tau r^\beta .
\]
Since $\eta_0<\beta\leqslant d_*$ and $\tau<\eta_0^3/100$,
\[
 H^\tau r^\beta\lesssim H^{\tau-\beta}(r/\delta)^{d_*},\qquad
 (\log(2K))^n H^\tau r^\beta=o(\delta^{-\eta_0^3}r^{\eta_0})
\]
for every fixed $n$, using $H\geqslant K^{b_0}/L$.
Hence Lemma~\ref{lem:twoends} with $\eta=\eta_0$, $B\lesssim_*uH^{\tau-\beta}$
and $F\lesssim H^\omega$ yields
\[
 \begin{aligned}
 H^{2\omega}/a_1&\gtrsim F\#\mathcal T
 \gtrsim_*H^{d/2-2\eta_0}(uH^{\tau-\beta})^{-1/2}u^{3/2}H^{-\zeta},\\
 H^{2\omega}&\gtrsim_* ua_1 H^{(d+\beta)/2-2\eta_0-\zeta-\tau/2}
 \gtrsim_* H^{\delta_0-2\eta_0-\zeta-3\tau/2},
 \end{aligned}
\]
impossible since $(d+\beta)/2=2\beta$ and $2\omega+2\eta_0+\zeta+3\tau/2<\delta_0$.
\end{proof}

Choose $\psi\in C_c^\infty([-1,1])$ with translates summing to one
over $\Z$, and put
\[
 \psi_\nu(\xi)=\psi(H(\xi-\nu)),\qquad
 m_I=\sum_{\nu\in I}\psi_\nu,\qquad G_I=m_I(D)G .
\]
Only centers in $[-2,2)$ contribute on $\supp\widehat G$.
At a fixed level the $m_I$ have bounded overlap. Their positive-order
derivatives vanish beyond $1/H$ from the endpoints, so
$\|m_I^{(j)}\|_\infty+\|m_I^{(j+1)}\|_1\lesssim_j H^j$.
Write $I^+$ for the concentric interval of length $12/A_I$ and
$P_z(J)=|\V\ind_J(D)G(z)|$. For tree intervals $I,P$ and
$\|m\|_\infty+\operatorname{Var}(m)\lesssim1$, Stieltjes integration on $I^+$ yields
\begin{equation}\label{eq:hard}
 |\V m(D)G_{I\cap P}(z)|\leqslant
 \operatorname{Var}(m m_{I\cap P})\,\mathcal A_I(z)\lesssim\mathcal A_I(z),
 \qquad\mathcal A_I(z)=\sup_{J\subset I^+}P_z(J)
\end{equation}
with the supremum over intervals.

Let $d>0$ and let $\mathcal D(z)$ be a measurable choice of tree intervals
on $E$, with level $A$ subfamily $\mathcal D_A$ satisfying
\begin{equation}\label{eq:pack}
 \#\mathcal D_A\lesssim H^{-\tau/2}A^\beta,\qquad
 \#\{I\in\mathcal D_A:I\subseteq J\}\lesssim H^\kappa(A/A_J)^\beta
 \quad(A_J\leqslant A),
\end{equation}
for each tree interval $J$, where $\kappa=\tau/100$. Fix
$a_0=b_0\tau/4$, $c_0=b_0\tau/10^5$. Since $\beta\leqslant1/2$, a nonempty
level has $A\gtrsim H^\tau\gtrsim_L K^{4a_0}$, hence $A\geqslant K^{a_0}$.

\begin{proposition}\label{pr:remove}
Assume $\br(D)$ and $\lambda^2 M^{2/3}>K^{D-2c_0}$. Fix the parent
exponent $\gamma>0$ in \eqref{eq:broad}. For sufficiently small $v>0$,
$0<u_0<v/10$, sufficiently small $b$ and sufficiently large $C'_j$,
outside a subset of $E$ of measure $o(M/\log(2K))$ there are disjoint
tree intervals $\mathcal N(z)$ satisfying
\begin{align}
 \#\mathcal N(z)&\leqslant K^{u_0/4},\qquad
 \sum_{J\in\mathcal N(z)}|\V G_J(z)|=o(\lambda),\label{eq:black}\\
 \sum_{I\in\mathcal D(z)}'\mathcal A_I(z)&\leqslant K^{-v}\lambda .
 \label{eq:error}
\end{align}
The prime omits intervals contained in a member of $\mathcal N(z)$.
\end{proposition}

\begin{proof}
Put $e=c_0/100$. Fix the tests of $\br(D)$ at smaller scales $k$
with exponent $0<\gamma_1<e/1000$ and lengths $k^{-1}\leqslant r\leqslant
k^{-\widetilde b}$ for some $0<\widetilde b<1$. Take $v<e/100$, choose $u_0$ as above, then
\[
 0<\eta<\min(\gamma/4,u_0/20),\quad \eta'=\eta a_0/10,\quad
 0<\theta<a_0(\eta')^3/100,\quad 0<b<\theta/(3\eta).
\]
Include the cutoffs $m_I$ in the parent derivative bounds.

At each point discard $\mathcal A_I<K^{-20}$ at total cost $O(HK^{-20})$.
Group the rest by level $A$, dyadic size of $\mathcal A_I$ and index
modulo $25$ at that level. In each group $\mathcal G$ record the first
tree interval $J$ in a fixed order satisfying
\[
 \#\{I\in\mathcal G:I\subseteq J\}>K^\theta r^\eta\#\mathcal G,\qquad r=1/A_J .
\]
Delete those $I$ and repeat. For the number $n_r$ of records at scale $r$
in one group, successive deletions give, if $n_r\geqslant1$,
\[
 H^{-1}\leqslant r<K^{-\theta/\eta},\qquad
 1\leqslant H(1-K^\theta r^\eta)^{n_r-1}
 \quad\Longrightarrow\quad n_r\lesssim_* K^{-\theta}r^{-\eta}.
\]
Let $\mathcal N(z)$ consist of the maximal records over the $O(\log^2(2K))$
groups. Since $m_J$ has support in an interval of length $6r\in[K^{-1},K^{-b}]$,
\eqref{eq:broad} gives
\[
 \#\mathcal N(z)\lesssim_* K^\eta,\quad
 \sum_{J\in\mathcal N(z)}|\V G_J(z)|
 \lesssim_*\lambda K^{-\theta}\sum_{r<K^{-\theta/\eta}}r^{\gamma-\eta}
 \lesssim_*\lambda K^{-\theta\gamma/\eta},
\]
proving \eqref{eq:black}.

Suppose \eqref{eq:error} fails on mass at least $M/\log^2(2K)$. The sum
over all survivors, including those covered by records of other groups,
is then $\gtrsim K^{-v}\lambda$. Pigeonholing a largest contributing group
and its dyadic cardinality yields $\asymp U$ survivors per point on mass
$\gtrsim_* M$, with $\mathcal A_I\asymp a_1\gtrsim K^{-20}$ and
\begin{equation}\label{eq:U}
 U\lesssim H^{-\tau/2}A^\beta,\quad Ua_1\gtrsim_*K^{-v}\lambda,\quad
 \#\{I:\operatorname{mid}I\in J'\}\lesssim UK^\theta r^\eta
 \quad(r=|J'|\geqslant1/A).
\end{equation}
The last bound follows by covering with comparable tree intervals.
At $r=1/A$ it gives $UK^\theta\gtrsim A^\eta$.

For each surviving $I$ maximize $|J|^{-4\gamma_1}P_z(J)$ over the
dyadic subintervals of $I^+$, including $I^+$ itself.
The first maximizer in a fixed enumeration is measurable and exists
since $P_z(J)\lesssim|J|^{1/2}$ and $4\gamma_1<1/2$.
Any interval $J'\subseteq I^+$ splits, up to endpoints, into at most
two maximal dyadic pieces of each length. Thus
\[
 P_z(J')\leqslant2P_z(J)
 \sum_{2^{-n}|I^+|\leqslant |J'|}
 \left(\frac{2^{-n}|I^+|}{|J|}\right)^{4\gamma_1}
 \lesssim_{\gamma_1}P_z(J)\left(\frac{|J'|}{|J|}\right)^{4\gamma_1}.
\]
Taking the supremum gives
$a_1\lesssim\mathcal A_I(z)\lesssim_{\gamma_1}|J|^{-4\gamma_1}P_z(J)
\lesssim_{\gamma_1}|J|^{1/2-4\gamma_1}$.
Since $a_1\gtrsim K^{-20}$, we have $|J|\geqslant K^{-100}$ and
\begin{equation}\label{eq:terminal}
 P_z(J)\gtrsim a_1 K^{-400\gamma_1}\geqslant a_1 K^{-e}.
\end{equation}
Put $\nu=\operatorname{mid}J$, $v_J=\phi'(\nu)$, $S=\min(|J|^{-1},K)$,
$k=K/S$ and $\Phi=\phi_{\nu,S}$. Since $J$ meets $\supp\widehat G$,
$S\geqslant A/12$ and $|\nu|+3/S\leqslant a+42/A<3$. Set
\[
 \widehat F_J(\xi)=S^{-1}(\ind_J\widehat G)(\nu+\xi/S),\qquad
 X=(x+v_Jt)/S,\qquad T=t/S^2.
\]
Changing variables gives
\[
 \V\ind_J(D)G(z)=e^{i(x\nu+t\phi(\nu))}V_\Phi F_J(X,T),\qquad
 \|F_J\|_2^2=S^{-1}\|\ind_J(D)G\|_2^2.
\]
Here $\supp\widehat F_J\subset[-1/2,1/2]$. For $k>k_0$ with $k_0$ large,
$S=1/|J|$. Each scale-$k$ test $m$ of length $r$ pulls back to a multiplier
of bounded variation supported in length $r|J|$. By Stieltjes integration
and the bound for $P_z(J')$,
\[
 |V_\Phi m(D)F_J(X,T)|
 \leqslant C\sup_{\substack{J'\subseteq J\\|J'|\leqslant r|J|}}P_z(J')
 \leqslant C_{\gamma_1} r^{4\gamma_1}P_z(J)
 \leqslant r^{2\gamma_1}P_z(J)
\]
after increasing $k_0$, since $r\leqslant k_0^{-\widetilde b}$.

For the group and cardinality class fixed in \eqref{eq:U}, let
$\nu_{I,J}$ be the restriction of $\mu$ to points where $(I,J)$ occurs.
Keep a common length $|J|$ of greatest total mass among the $O(\log(2K))$ choices. Then
\[
 UM\gtrsim\sum_{I,J}\nu_{I,J}(\R^2)\gtrsim_* UM,\qquad
 \sum_{I,J}\|\ind_J(D)G\|_2^2\lesssim1 .
\]
Indeed the multiplicity at a point is $O(U)$, the $I^+$ have bounded
overlap and for fixed $I$ the distinct $J$ are disjoint up to endpoints.

The preimage of the square of radius $r$ about $(X,T)$ is
\[
 \Pi_J(z,r)=\{(x',t'):|t'-t|\leqslant S^2r,\quad
     |x'-x+v_J(t'-t)|\leqslant Sr\}.
\]
We claim that at least half the total mass of the pairs satisfies both
\begin{align}
 \nu_{I,J}(\Pi_J(z,r))&\leqslant 2K^{2e}B_1r,\quad
 B_1=H^{\kappa/2}S^{3/2}U^{-1/2},\qquad 1\leqslant r\leqslant2k^2,
 \label{eq:linearP}\\
 \nu_{I,J}(\Pi_J(z,2k^2))&\leqslant K^{2e}B_2,\qquad
 B_2=H^{\zeta+\kappa/2}MS^{-d/2}U^{-1/2}.\label{eq:topP}
\end{align}
Otherwise round each violating radius in \eqref{eq:linearP} up to the
next dyadic value or $2k^2$, whichever is smaller. Among $O(\log(2K))$
choices of bound and radius, one has
\[
 \int u_z\,d\mu(z)\gtrsim_* UM,\qquad
 u_z=\#\{(I,J)\text{ at }z:\nu_{I,J}(\Pi_J(z,r))>B\},
\]
where
\[
 B=\begin{cases}
 K^{2e} B_1r,&1\leqslant r\leqslant2k^2\quad\text{(i)},\\
 K^{2e} B_2,&r=2k^2\quad\text{(ii)} .
 \end{cases}
\]
Since $u_z\lesssim U$ and $\mu(E_0)=M$, the set
$E_2=\{z:u_z\geqslant (2M)^{-1}\int u_w\,d\mu(w)\}$
satisfies $\mu(E_2)\gtrsim_* M$ and $u_z\gtrsim_* U$ on $E_2$.

Tile by squares $Q$ of side $S^2r$. At $z=(x,t)\in Q\cap E_2$
assign each violating pair the label $(Q,I,J,n)$, $n=\lfloor(x+v_Jt)/(Sr)\rfloor$.
Choose one witnessing box $\Pi_J(z,r)$ per label. For fixed $(I,J)$
the boxes have bounded overlap, since
\[
 (x',t')\in\Pi_J(z,r)\ \Longrightarrow\quad
 \dist((x',t'),Q)\lesssim S^2r,\qquad |x'+v_Jt'-nSr|\leqslant2Sr .
\]
If $\mathcal L_Q$ counts labels in $Q$, this gives
\[
 B\sum_Q\mathcal L_Q\lesssim\sum_{I,J}\nu_{I,J}(\R^2)\lesssim UM.
\]

Apply Lemma~\ref{lem:twoends} after normalizing $Q$ to side one, with the image of
$\mu|_{Q\cap E_2}$ and $\delta$ a sufficiently small multiple of $1/S$.
The slopes $-v_J$ at one point are $10\delta$-separated since the grouping
modulo $25$ and curvature give
\[
 |v_J-v_{J'}|\geqslant c|\operatorname{mid}J-\operatorname{mid}J'|
 \geqslant c(100-12)/A\gtrsim S^{-1}.
\]
Each label fixes the line $x+v_Jt=nSr$ within normalized error $1/S$,
so $F=O(1)$. By \eqref{eq:linear} and \eqref{eq:profile} the normalized mass of a
ball of radius $\rho\in[\delta,1]$ is $\lesssim C\rho^{d'}$, where
\[
 \begin{array}{c|cc}
 &d'& C\\ \hline
 \text{(i)}& 1 & S^2r\\
 \text{(ii)}& d & MH^\zeta
 \end{array}
 \qquad
 \frac{B S^{d'/2}}C= K^{2e} H^{\kappa/2}U^{-1/2}.
\]
Indeed in (ii) the side is $2K^2$ and $\delta K^2\gtrsim K^2/S\geqslant K$,
so one uses the bound at $K$ or the total mass at the extreme scales.

For $\delta\leqslant\rho\leqslant1$ let $N$ count the violating slopes
in an interval of length $\rho$. If $\rho\geqslant1/A$ cover the corresponding
midpoints by comparable tree intervals and use \eqref{eq:pack} and \eqref{eq:U}.
Otherwise use separation and $UK^\theta\gtrsim A^\eta$. Thus
\[
 N\lesssim H^\kappa(S\rho)^\beta,\qquad
 \frac{N}{u_z}\lesssim_* K^\theta\max(\rho^\eta,A^{-\eta})
 \leqslant K^\theta\rho^{\eta'}.
\]
Here $A^{-\eta}\leqslant K^{-10\eta'}$ and $\rho\gtrsim K^{-1}$.
Since $S\geqslant K^{a_0}/12$, we have $K^\theta\log^n(2K)=o(S^{(\eta')^3})$
for every fixed $n$. Thus \eqref{eq:DO} applies with exponent $\eta'$ and
slope constant $O(H^\kappa)$, as $\beta\leqslant\min(d',2-d')$.
By $2\eta'<e$ and the common identity for $B$,
\[
 B\mathcal L_Q\gtrsim_* K^{-e}H^{-\kappa/2}U^{3/2}
 \frac{B S^{d'/2}}C\mu(Q\cap E_2)
 = K^e U\mu(Q\cap E_2).
\]
Summation gives $UM\gtrsim_* K^eUM$, a contradiction.

Restrict each $\nu_{I,J}$ to the points satisfying \eqref{eq:linearP}
and \eqref{eq:topP}, obtaining $\nu'_{I,J}$ of combined mass $\gtrsim_*MU$.
Tile the $(X,T)$-plane by squares $Q$ of side $k^2$ and write $\sigma$
for the image of $\nu'_{I,J}$ restricted to $Q$. For a square $P$ of side
$r\geqslant1$, the preimage of $P\cap Q$ lies in $\Pi_J(z,\min(r,k^2))$
for any retained $z$ mapping into $P\cap Q$. Hence
\[
 \sigma(P)\leqslant 2K^{2e}B_1\min(r,k^2),\qquad \sigma(Q)\leqslant K^{2e}B_2.
\]

Let $X_0$ be the spatial center of $Q$ and choose $\chi_*\in C_c^\infty((-3/4,3/4))$
equal to one on $[-1/2,1/2]$. Localize by
\[
 F_Q=\chi_*(D)(\ind_{\{|X-X_0|\leqslant CK^ek^2\}}F_J).
\]
On squares meeting the image of $Q_0$ we have $|T|\lesssim k^2$.
For $m=1$ or any smaller-scale test, the kernel of $V_\Phi m(D)\chi_*(D)$
has phase $\Psi(\xi)=(X-Y)\xi+T\Phi(\xi)$. Outside the spatial cutoff,
\[
 |\Psi'|\gtrsim|Y-X_0|,\qquad
 |\Psi^{(j+2)}|\lesssim_j k^2,\qquad
 |(m\chi_*)^{(j)}|\lesssim_j k^j\quad(j\geqslant0).
\]
Since $\chi_*(D)F_J=F_J$, integrating by parts $N$ times and applying
Cauchy--Schwarz gives
\[
 |V_\Phi m(D)(F_J-F_Q)|\lesssim_N
 \|F_J\|_2\left(\int_{CK^ek^2}^\infty(k/y)^{2N}\,dy\right)^{1/2}
 \lesssim_e K^{-100}\|F_J\|_2
\]
for $e(N-1/2)\geqslant100$. By \eqref{eq:terminal},
$P_z(J)\gtrsim K^{-20-e}$ at retained points. Thus the uniform error
$\Delta\lesssim_e K^{-100}$ is $o(K^{-\gamma_1}P_z(J))$.
For $k>k_0$ the test range gives
$r^{\gamma_1}-r^{2\gamma_1}\geqslant K^{-\gamma_1}/2$, so
\[
 |V_\Phi m(D)F_Q|\leqslant r^{2\gamma_1}P_z(J)+\Delta
 \leqslant r^{\gamma_1}(P_z(J)-\Delta)\leqslant r^{\gamma_1}|V_\Phi F_Q|.
\]
Hence these points are broad for $F_Q$, with $|V_\Phi F_Q|\geqslant P_z(J)/2$.
By H\"older and $\br(D)$ for $\sigma/(2K^{2e}B_1)$,
\[
 \int_Q|V_\Phi F_J|^2\,d\sigma
 \leqslant4\sigma(Q)^{1/3}\|V_\Phi F_Q\|_{L^3(d\sigma)}^2
 \lesssim k^DK^{2e}B_1^{2/3}B_2^{1/3}\|F_Q\|_2^2 .
\]
For $k\leqslant k_0$ this follows from compact Fourier support and
$\sigma(Q)\lesssim_{k_0}K^{2e}\min(B_1,B_2)$. There are $O(1)$ time rows,
and the spatial cutoffs overlap $O(K^e)$ times. Consequently
\[
 \sum_Q\|F_Q\|_2^2\lesssim K^e\|F_J\|_2^2=K^e S^{-1}\|\ind_J(D)G\|_2^2 .
\]
Summing in $Q,I,J$, using bounded frequency overlap and \eqref{eq:terminal}, yields
\[
 MUa_1^2K^{-2e}\lesssim_*\sum_{I,J}\int|\V\ind_J(D)G|^2\,d\nu'_{I,J}
 \lesssim K^{3e}k^D S^{-1}B_1^{2/3}B_2^{1/3}.
\]
By \eqref{eq:U}, $\lambda^2\lesssim_* K^{2v} U^2 a_1^2$.
Inserting the projection bounds and using $S\geqslant A/12$ and $\beta=d/3$ gives
\[
 \begin{aligned}
 S^{-1} B_1^{2/3}B_2^{1/3}
 &=H^{\kappa/2+\zeta/3}M^{1/3}U^{-1/2}S^{-d/6},\\
 U^{1/2}S^{-d/6}&\lesssim H^{-\tau/4}A^{\beta/2}S^{-d/6}\lesssim H^{-\tau/4}.
 \end{aligned}
\]
Since $5e+2v<6e$, we obtain
\begin{equation}\label{eq:gain}
 \lambda^2 M^{2/3}\lesssim_*K^{D+6e}H^{\kappa/2+\zeta/3}
 U^{1/2}S^{-d/6}\lesssim_* K^{D+6e}H^{-29\tau/120}.
\end{equation}
This contradicts the hypothesis since $H\geqslant K^{b_0}/L$ and
$6e+2c_0<29b_0\tau/120$.
\end{proof}

Assume $\br(D)$ and $\lambda^2M^{2/3}>K^{D-2c_0}$. Fix
$0<\omega<\tau/100$, an integer $N>200/(b_0\omega)$ and then $L$ as in
Lemma~\ref{lem:six} with $\eps_1=\delta_0$. For $0<\gamma\leqslant\gamma_*$
choose $v$ by Proposition~\ref{pr:remove}. Use $\br(D)$ on $[-a',a']$,
$a<a'<5/4$, at scale $k=\sqrt W=K/\sqrt H$. Choose its exponents
$\gamma_0,b'$ and then $u_0,b$ in Proposition~\ref{pr:remove} with
\[
 0<\gamma_0<\min(\gamma/4,v/8),\quad
 0<u_0<\min(v/10,\gamma b'/100),\quad 0<b<b'/4 .
\]
For every scale-$k$ test $m$ of length $r$, Leibniz's rule gives
\[
 K^{-1}\leqslant k^{-1}\leqslant r\leqslant k^{-b'}\leqslant K^{-b'/2},
 \qquad \|(m m_P)^{(j)}\|_\infty+\|(m m_P)^{(j+1)}\|_1
 \lesssim_j(k+H)^j\lesssim_j K^j .
\]
Here a differentiated factor is estimated in $L^1$. Enlarging $C'_j$ makes
$m$ and $m m_P$ admissible parent tests.

If $d=0$, all points of $E$ remain broad at scale $k$. By
Lemma~\ref{lem:choose} and \eqref{eq:BD} some $W$-square $B$ satisfies
\[
 \mu(E\cap B)\gtrsim_* MH^{-h},\qquad
 \lambda^2(MH^{-h})^{2/3}\lesssim_*\|\V G\|_{L^3(E\cap B,d\mu)}^2
 \lesssim k^D .
\]

For $d>0$ expand $(\psi_\nu\widehat G)(\nu+s/H)$ on $[-2,2]$ in
the basis $e^{-i\pi js/2}$ with coefficients $c_{\nu,j}$. Group translations
$y_j=\pi jH/2$ by $j\sim l$ if $y_j\in[lW,(l+1)W)$, $l\in\Z$. For
$T=(\nu,l)$ and $q\in C_c^\infty((-2,2))$ equal to one on $[-1,1]$, put
\[
 \widehat g_T(\nu+s/H)=q(s)\sum_{j\sim l}c_{\nu,j}e^{-i\pi js/2},
 \qquad p_T=H^{-1}\sum_{j\sim l}|c_{\nu,j}|^2 .
\]
Then $G_I=\sum_{\nu_T\in I}g_T$ in $L^2$. By Parseval in $s$ and bounded
overlap across $\nu$, for every subfamily $\mathcal T$,
\[
 \Big\|\sum_{T\in\mathcal T}g_T\Big\|_2^2\lesssim\sum_{T\in\mathcal T}p_T,
 \qquad \sum_T p_T=\tfrac14\sum_\nu\|\psi_\nu\widehat G\|_2^2\lesssim1.
\]
Put $r_T=|x+t\phi'(\nu)-lW|/W$. For $m=1$ or any scale-$k$ test,
with constants depending only on $N$, phase bounds, $q$ and the derivative
bounds for $m$,
\begin{equation}\label{eq:packet}
 |\V m(D)g_T(z)|\lesssim_N
 \frac{\sqrt{Wp_T}}H(1+|t|/K^2)^N w_T(z),\qquad w_T=(1+r_T)^{-N}.
\end{equation}
Indeed, put $\xi=\nu+s/H$ and $\Phi_j(s)=(x-y_j)\xi+t\phi(\xi)$.
For $r_T\geqslant C(1+|t|/K^2)$ and $|s|\leqslant2$,
\[
 H|\Phi_j'|\geqslant r_T W-W-O(|t|/H)\gtrsim r_T W,\qquad
 |\Phi_j^{(i)}|\lesssim_i |t|/H^2\lesssim r_T W/H\quad(i\geqslant2).
\]
Since $k,H\leqslant W$,
$\|\partial_s^i(q(s)m(\nu+s/H))\|_\infty\lesssim_i(W/H)^i$.
Integrating by parts $N$ times in this range and taking absolute values
elsewhere gives \eqref{eq:packet} by
\[
 \left|\int e^{i\Phi_j(s)}q(s)m(\nu+s/H)\,ds\right|
 \lesssim_N (1+|t|/K^2)^N w_T,\qquad
 \sum_{j\sim l}|c_{\nu,j}|\lesssim(W/H)^{1/2}(Hp_T)^{1/2}.
\]

For $0<d<3/2$ retain on each $W$-square $B$ the tubes with
$r_T(z_B)\leqslant C H^\omega$ at its center. Let $e_\nu$ be the sum of
$p_T$ over retained tubes at $\nu$, constant on $B$. Since $r_T$
varies by $O(1)$ on $B$, \eqref{eq:packet} and Cauchy--Schwarz give there
\[
 \sum_{T\ {\rm discarded}}|\V m(D)g_T|
 \lesssim_N \frac{\sqrt W}H
    \Big(H\sum_{n\gtrsim H^\omega} n^{-2N}\Big)^{1/2}
 \lesssim_N K H^{-\omega(N-1/2)}=O_L(K^{-100})
\]
by $H\geqslant K^{b_0}/L$. For $d=3/2$ put
$e_\nu(z)=\sum_{\nu_T=\nu}p_Tw_T(z)$. In both cases Lemma~\ref{lem:root}
applies with intercepts $lW$, using $H^{-N\omega}\sum_Tp_T\lesssim H^{-20}$
in the second case.

Where \eqref{eq:root} holds, take
\[
 \mathcal D=\{I:N_I>H^{-\kappa}\Lambda A_I^{-\beta},\
                  N_J<\Lambda A_J^{-\beta}\ \text{for all }J\supsetneq I\},
\]
and take $\mathcal D=\varnothing$ elsewhere. Since $W_J=N_J$ on strict
ancestors of selected intervals,
\[
 H^{-\kappa}\Lambda A^{-\beta}\#\{I\in\mathcal D_A:I\subseteq J\}
 \leqslant \sum_{I\in\mathcal D_A,\ I\subseteq J}W_I
 \leqslant W_J\leqslant\Lambda A_J^{-\beta}
\]
with an extra factor $H^{-\tau}$ at the root. Thus \eqref{eq:pack} holds.
Proposition~\ref{pr:remove} and Lemma~\ref{lem:root} give \eqref{eq:root},
\eqref{eq:black} and \eqref{eq:error} on $E'\subset E$ of mass $\gtrsim_* M$.
For $z\in E'$ partition the complement of $\bigcup\mathcal N(z)$ in
the root into maximal tree intervals. Splitting strict ancestors produces
at most $1+L\log_L H\,K^{u_0/4}$ pieces. On summing over them,
$|\sum_P \V G_P(z)|\geqslant\lambda-o(\lambda)$ by \eqref{eq:black}. Every $I\in\mathcal D(z)$
meeting one of them is counted in \eqref{eq:error}.
Thus some piece $P=P(z)$ satisfies
\[
 |\V G_P(z)|\geqslant 2K^{-u_0/2}\lambda,\qquad
 \sum_{I\in\mathcal D(z),\ I\cap P\ne\varnothing}\mathcal A_I(z)
  \leqslant K^{-v}\lambda .
\]

For $0<d<3/2$ choose $B$ with $\mu(E'\cap B)\gtrsim_* MH^{-d-h}$.
Here $\mathcal D$ is constant on $E'\cap B$. For every tree interval $P$ put
\[
 h_P=\sum_{\substack{T\ {\rm retained}\\ \nu_T\in P\setminus\bigcup\mathcal D}}g_T,
 \qquad \supp\widehat h_P\subset[-a-3/H,a+3/H]\subset[-a',a'] .
\]
At $z\in E'\cap B$ take the piece $P$ above. Up to discarded tubes,
$G_P-h_P$ is the sum of $G_{I\cap P}$ over maximal $I\in\mathcal D$
meeting $P$. By \eqref{eq:hard} and \eqref{eq:error},
$|\V m(D)(G_P-h_P)|\lesssim K^{-v}\lambda$.
Thus $|\V h_P|\geqslant K^{-u_0/2}\lambda$, and the parent test $m m_P$ gives
\[
 \frac{|\V m(D)h_P|}{r^{\gamma_0}|\V h_P|}
 \lesssim K^{u_0/2}\frac{r^\gamma+K^{-v}}{r^{\gamma_0}}
 \leqslant K^{u_0/2}\big(K^{-b'(\gamma-\gamma_0)/2}+K^{-v+\gamma_0}\big)=o(1).
\]
For $\nu\notin\bigcup\mathcal D$ no cap acts on the path to the root,
so $a_\nu=e_\nu$ in \eqref{eq:flow}. Parseval at each level gives
\[
 \sum_P\|h_P\|_2^2\lesssim(1+\log_L H)\sum_{\nu\notin\cup\mathcal D}a_\nu
 \leqslant(1+\log_L H)W_{\rm root}.
\]
The broad sets $\Omega_P$ for $h_P$ in $B$ cover $E'\cap B$.
By \eqref{eq:BD} and $\ell^2\subset\ell^3$,
\[
 K^{-u_0}\lambda^2(MH^{-d-h})^{2/3}
 \lesssim_*\Big(\sum_P\|\V h_P\|_{L^3(\Omega_P,d\mu)}^3\Big)^{2/3}
 \lesssim k^D\sum_P\|h_P\|_2^2 \lesssim_* k^D\Lambda .
\]
As $H^{2d/3}\Lambda=H^{\delta_0}$, this and the $d=0$ estimate give
\[
 \lambda^2M^{2/3}\lesssim_* K^{D+u_0}H^{-D/2+2h/3+\delta_0}
 \leqslant K^{D+u_0}H^{-D_0/3}=o(K^{D-2c_0})
\]
by $u_0<c_0$ and $b_0D_0/3>3c_0$.

It remains to treat $d=3/2$, when $\beta=1/2$, $1\leqslant K/H<L$.
Choose a Schwartz function $\Omega_0$ with compact Fourier support
and $|\Omega_0|\geqslant1$ on $[-1,1]$. Put $F_I=\Omega_0(t/K^2)\V G_I$.
For $A=4/|I|$ and $\xi_I=\operatorname{mid}I$ set
$D_I(z)=|x+t\phi'(\xi_I)|+|t|/A$. For $\nu_T\in I$ the mean value theorem gives
\[
 W|r_T(z')-r_T(z)|\leqslant |x'-x+(t'-t)\phi'(\nu_T)|
 \lesssim D_I(z'-z).
\]
Since $W\geqslant H$, summation and capping preserve the comparison
\begin{equation}\label{eq:comp}
 P(z')\leqslant (1+CD_I(z'-z)/H)^N P(z),
 \qquad P=N_J,W_J,\quad J\subseteq I .
\end{equation}
Fix a nonnegative Schwartz function $\Psi$ with compact Fourier support,
$\int\Psi=1$ and $\Psi(0)>0$. Put
\[
 \Psi_I(z)=A^{-3}\Psi\left(\frac{x+t\phi'(\xi_I)}A,\frac{t}{A^2}\right),\qquad
 \chi_I=\Psi_I*\ind_{\{N_I\leqslant H^{-\kappa/2}\Lambda A^{-1/2}\}} .
\]
If $D_I(z'-z)\leqslant AH^{\kappa/(8N)}$, \eqref{eq:comp} bounds the ratio
of the two values of $N_I$ by $(1+CH^{\kappa/(8N)})^N\leqslant H^{\kappa/3}$
when $N_I>0$ and $H$ is large. Rapid decay elsewhere gives, for every $B>0$,
\begin{equation}\label{eq:tails}
 \chi_I=O_B(H^{-B})\ \text{if }N_I\geqslant\Lambda A^{-1/2},
 \quad 1-\chi_I=O_B(H^{-B})\ \text{if }N_I\leqslant H^{-\kappa}\Lambda A^{-1/2}.
\end{equation}

Define $Y_I$ from the leaves upwards by
\[
 Y_I=\begin{cases}
 \chi_I F_I,&A_I=H,\\
 \chi_I\displaystyle\sum_{J\text{ child of }I}Y_J,&A_I<H .
 \end{cases}
\]
Since $w_T>0$, either $N_I,W_I>0$ everywhere or all $p_T$ with $\nu_T\in I$
vanish. In the latter case $F_I=Y_I=0$. We omit such subtrees in all
estimates involving reciprocal weights. If $N_I>W_I$, then $A_I\leqslant H$ gives
$W_I=\Lambda A_I^{-1/2}\geqslant H^{-3/2+\delta_0}\geqslant H^{-3}$.
Since $N_I\leqslant\sum_Tp_T\lesssim1$, \eqref{eq:tails} yields $\chi_I^3N_I\lesssim H^{-3}\leqslant W_I$.
For $N_I=W_I$ use $0\leqslant\chi_I\leqslant1$. Thus at every level
\begin{equation}\label{eq:cancel}
 \chi_I^3 N_I\lesssim W_I,\qquad
 \chi_I^6 W_I^{-2}\lesssim N_I^{-2}.
\end{equation}

\begin{lemma}\label{lem:six}
For every $\eps_1>0$ one can choose a large power of two $L$ such that
\begin{equation}\label{eq:six}
 \sum_I\mathcal I_I\lesssim_{\eps_1,N,L} K^{\eps_1},\qquad
 \mathcal I_I=\int_{\R^2}|Y_I|^6 W_I^{-2}\,dz .
\end{equation}
\end{lemma}

\begin{proof}
Expanding the recursion gives
\[
 Y_I=\sum_{\substack{B\subseteq I\\ A_B=H}} F_B
           \prod_{B\subseteq J\subseteq I}\chi_J .
\]
Both endpoints of each path occur, with just one factor when $B=I$.
In the coordinates
\[
 U=A(\xi-\xi_I),\qquad
 V=A^2\big[\sigma-\phi(\xi_I)-\phi'(\xi_I)(\xi-\xi_I)\big],
\]
we have $|U|+|V|\lesssim1$ on $\supp\widehat F_B$. Indeed,
$|\xi-\xi_I|\leqslant 2/A+1/H$ there and
\[
 \widehat F_B(\xi,\sigma)=K^2\widehat G_B(\xi)
   \widehat\Omega_0\big(K^2(\sigma-\phi(\xi))\big),
 \qquad |\sigma-\phi(\xi)|\lesssim K^{-2}.
\]
For $B\subseteq J\subseteq I$, the convolution defining $\chi_J$ gives
\[
 \supp\widehat\chi_J\subseteq\supp\widehat\Psi_J,\qquad
 \widehat\Psi_J(u,v)=\widehat\Psi\big(A_Ju,A_J^2(v-\phi'(\xi_J)u)\big).
\]
Thus on $\supp\widehat\chi_J$ we have
\[
 |u|\lesssim A_J^{-1},\qquad |v-\phi'(\xi_J)u|\lesssim A_J^{-2}.
\]
The Fourier support of a product lies in the sum of these compact supports.
Since $|\xi_J-\xi_I|\leqslant2/A$, the shifts satisfy
\[
 |\Delta U|+|\Delta V|=A|u|+A^2|v-\phi'(\xi_I)u|
 \lesssim A/A_J+(A/A_J)^2,\qquad
 \sum_{B\subseteq J\subseteq I} A/A_J\leqslant\sum_{j\geqslant0}L^{-j}\leqslant2.
\]
Hence $|U|+|V|\lesssim1$ on $\supp\widehat Y_I$, uniformly in $L$ and the depth.
For $L^2\leqslant A\leqslant H/L^2$ and $z_0=(x_0,t_0)$ localize by
\[
 \psi_{z_0}(z)=\Psi\left(\frac{x-x_0+\phi'(\xi_I)(t-t_0)}{AL^2},
                         \frac{t-t_0}{A^2L^2}\right).
\]
For each child $J$, the bound in its own coordinates gives
$|\xi-\xi_J|\lesssim(AL)^{-1}$ and $|\sigma-\phi(\xi)|\lesssim(AL)^{-2}$
on $\supp\widehat Y_J$. Here $A\geqslant L^2$ keeps $\xi$ in $[-3,3]$ for
large $L$. Multiplication by $\psi_{z_0}$ shifts $U,V$ by $O(L^{-2})$.
Taylor expansion at $\xi_I$ therefore gives on $\supp\widehat{\psi_{z_0}Y_J}$
\[
 |U-A(\xi_J-\xi_I)|\lesssim L^{-1},\qquad
 |V-\tfrac12\phi''(\xi_I)U^2|\lesssim L^{-2}+A^{-1}\lesssim L^{-2}.
\]
Since $|\phi''|\geqslant c$, with $R_1,R_2$ large fixed we obtain
\[
 U'=U/R_1,\quad V'=2V/(R_1^2\phi''(\xi_I)),\quad
 |U'|\leqslant1/4,\quad |V'-(U')^2|\leqslant\delta=R_2L^{-2}.
\]
This change contributes the same factor to all $L^6$ norms. The centers
are spaced $\asymp L^{-1}$, so a bounded coloring leaves at most one
child per $\sqrt\delta$ cap in each color, each child meeting $O(1)$
caps. The cap projections reduce to interval projections in the horizontal
frequency, uniformly bounded on $L^6$ by Fubini and the Riesz theorem.
The $Y_J$ have bounded derivatives of all orders. Apply
\cite[Theorem~1.1]{BD} to the localized Schwartz sums in each color
with exponent $\rho/12$. Since $\delta^{-\rho/2}\lesssim_\rho L^\rho$,
H\"older with $N_I=\sum_JW_J$ gives
\[
 \Big\|\psi_{z_0}\sum_J Y_J\Big\|_6^6
 \leqslant C_\rho L^\rho\Big(\sum_J\|\psi_{z_0}Y_J\|_6^2\Big)^3
 \leqslant C_\rho L^\rho N_I(z_0)^2
       \sum_J\frac{\|\psi_{z_0}Y_J\|_6^6}{W_J(z_0)^2}.
\]
For the arguments $(u,v)$ of $\Psi$ in $\psi_{z_0}$ we have
$D_I(z-z_0)=AL^2(|u|+|v|)$ and $dz_0=A^3L^4\,du\,dv$.
By $AL^2\leqslant H$, \eqref{eq:comp}, rapid decay and $\Psi(0)>0$,
\[
 \int|\psi_{z_0}(z)|^6P(z_0)^{-2}\,dz_0\asymp_N A^3L^4 P(z)^{-2},
 \qquad P=N_I,W_J.
\]
Divide by $N_I(z_0)^2$ and integrate in $z_0$. By Tonelli and \eqref{eq:cancel},
\[
 \mathcal I_I\leqslant C\int\Big|\sum_JY_J\Big|^6N_I^{-2}\,dz
 \leqslant C_{\rho,N}L^\rho\sum_J\mathcal I_J ,
\]
with constants independent of $K,L$ and depth. At the remaining
nonterminal levels $A\in\{1,L,H/L\}$ the same recursion holds with $CL^5$,
since $W_J\leqslant N_I$ and $|\sum_JY_J|^6\leqslant L^5\sum_J|Y_J|^6$.

At a leaf $I$, \eqref{eq:tree} gives $N_I=\sum_{\nu_T\in I}p_Tw_T$.
Since $Y_I=\chi_I F_I$, \eqref{eq:cancel} yields
\[
 \mathcal I_I=\int_{\R^2}\chi_I^6|F_I|^6 W_I^{-2}\,dz
 \lesssim\int_{\R^2}|F_I|^6 N_I^{-2}\,dz .
\]
There are four grid points in $I$, and the intercepts at each are spaced by $W$.
Thus $\sum_{\nu_T\in I}w_T\lesssim_N1$. By \eqref{eq:packet} with $m=1$, rapid decay of $\Omega_0$ and Cauchy--Schwarz,
\[
 |F_I|^2\lesssim_N\frac{W}{H^2}\langle t/K^2\rangle^{-2}
      \Big(\sum_{\nu_T\in I}\sqrt{p_T}\,w_T\Big)^2
 \lesssim_N\frac{W}{H^2}\langle t/K^2\rangle^{-2}N_I .
\]
Since $\int_\R w_T(x,t)\,dx\lesssim_N W$ and $\sum_Tp_T\lesssim1$,
\[
 \sum_{A_I=H}\mathcal I_I
 \lesssim_N\Big(\frac{W}{H^2}\Big)^3\sum_T p_T\int_{\R^2} \langle t/K^2\rangle^{-6}w_T\,dz
 \lesssim_N\Big(\frac{W}{H^2}\Big)^3 K^2 W
 = (K/H)^{10}\leqslant L^{10}.
\]
Take $0<\rho<\eps_1/4$ then $L$ with $C_{\rho,N}\leqslant L^\rho$.
With at most three exceptional levels, iteration now gives
\[
 \sum_{A_I=A}\mathcal I_I\lesssim_N L^{10}(CL^5)^3
     (H/A)^{2\rho}\lesssim_{N,L}H^{2\rho}.
\]
Summing over $1+\log_L H$ levels proves \eqref{eq:six}.
\end{proof}

\begin{proof}[Completion of the proof of Proposition~\ref{th:core}]
At $z\in E'$ take $P$ as above. For each leaf $B\subseteq P$,
\[
 1=\prod_{J\supseteq B}\chi_J+
 \sum_{I\supseteq B}(1-\chi_I)\prod_{J\supsetneq I}\chi_J ,
\]
where the empty product is one. Multiply by $F_B$ and sum over these leaves.
The first product includes $\chi_B$, and the term $I=B$ in the sum
contains $1-\chi_B$. Since $F_{I\cap P}$ is the sum of $F_B$ over the
leaves in $I\cap P$, we obtain
\begin{equation}\label{eq:tel}
 F_P=\left(\prod_{J\supsetneq P}\chi_J\right)Y_P+
 \sum_{\substack{I\cap P\ne\varnothing\\ A_I\leqslant H}}(1-\chi_I)
       \left(\prod_{J\supsetneq I}\chi_J\right)F_{I\cap P}.
\end{equation}
For $I\notin\mathcal D(z)$, either $N_I\leqslant H^{-\kappa}\Lambda A_I^{-1/2}$
or $N_J\geqslant\Lambda A_J^{-1/2}$ for some $J\supsetneq I$.
By \eqref{eq:tails} the coefficient is then $O(H^{-102})$.
There are at most $2H$ terms and $\|F_{I\cap P}\|_\infty\lesssim1$.
For selected $I$ use \eqref{eq:hard} and \eqref{eq:error}. Hence
\[
 \left|F_P-\left(\prod_{J\supsetneq P}\chi_J\right)Y_P\right|
 \lesssim H^{-101}+K^{-v}\lambda=o(K^{-u_0/2}\lambda)
\]
since $H>K/L$, $\lambda\geqslant K^{-5}$ and $v>u_0/2$.
On $Q_0$ we have $|\Omega_0(t/K^2)|\geqslant1$, so
$|Y_P|\geqslant K^{-u_0/2}\lambda$.
All $Y_P$ have Fourier support in a fixed compact set. With a single
Schwartz function $\varphi$ such that $Y_P=\varphi*Y_P$, H\"older gives
\[
 \int |Y_P|^6\,d\mu\leqslant
 \|\varphi\|_1^5\||\varphi|*\mu\|_\infty\|Y_P\|_6^6
 \lesssim\|Y_P\|_6^6,
\]
where we take $\varphi$ even and use \eqref{eq:linear} on dyadic annuli.
By \eqref{eq:six} with $\eps_1=\delta_0$,
\[
 K^{-3u_0}\lambda^6 M\lesssim_* \sum_P\int |Y_P|^6d\mu
 \lesssim\sum_P\|Y_P\|_6^6\leqslant\Lambda^2\sum_P\mathcal I_P
 \lesssim_L H^{-2+2\delta_0}K^{\delta_0}.
\]
Taking cube roots and using $M\leqslant K^2$ and $K/H<L$, we get
\[
 \lambda^2 M^{2/3}
 \lesssim_* K^{u_0+\delta_0/3} M^{1/3}H^{(-2+2\delta_0)/3}
 \lesssim_L K^{u_0+\delta_0}=o(K^{D-2c_0}).
\]
This proves \eqref{eq:target}. Taking the smallest $b$ and largest
derivative bounds over the finite grid gives \eqref{eq:step}. Iterating
from $\br(2)$ completes the proof.
\end{proof}

To sum the annular bounds we fix a real even $\chi_0\in C_c^\infty(\R)$
equal to one on $[-1,1]$ and supported in $[-2,2]$. Put
\[
 \vartheta=\chi_0-\chi_0(2\,\cdot),\qquad
 P_0=\chi_0(D),\quad P_j=\vartheta(2^{-j}D)\quad(j\geqslant1).
\]
Write $K^s_{j,t}$ for the kernel of $U_tJ^{-s}P_j$.

\begin{lemma}\label{lem:kernel}
Let $m=0,1$ and $B>1$. For $j\geqslant1$ set $N=2^j$.
If $|t|N^\alpha\leqslant1$, then
$|\partial_x^m K^s_{j,t}(x)|\lesssim_B N^{1+m-s}(1+N|x|)^{-B}$.
For $R\geqslant1$ and $R/2<|t|N^\alpha\leqslant R$,
\begin{align}
 |\partial_x^m K^s_{j,t}(x)|&\lesssim N^{1+m-s}R^{-1/2},\label{eq:station}\\
 |\partial_x^m K^s_{j,t}(x)|&\lesssim_B N^{1+m-s}(R+N|x|)^{-B}
       \quad(N|x|\notin[cR,CR]).\label{eq:nonstat}
\end{align}
For $|t|\leqslant1$,
\begin{equation}\label{eq:kernelzero}
 |\partial_x^m K^s_{0,t}(x)|\lesssim (1+|x|)^{-1-m-\alpha}.
\end{equation}
The constants are uniform for $s$ in compact subsets of $\R$.
\end{lemma}
\begin{proof}
For $j\geqslant1$, scaling $\xi=N\eta$ gives
\[
 \partial_x^m K^s_{j,t}(x)=\frac{N^{1+m-s}}{2\pi}\int
 e^{i(Nx\eta+tN^\alpha|\eta|^\alpha)}(i\eta)^m\chi_j(\eta)\,d\eta,
 \qquad \chi_j(\eta)=(N^{-2}+\eta^2)^{-s/2}\vartheta(\eta).
\]
For $|t|N^\alpha\leqslant1$ absorb the time factor into the amplitude and
integrate by parts. When $R/2<|t|N^\alpha\leqslant R$, the phase has second derivative of modulus
$\asymp R$ on each half annulus, higher derivatives $O_k(R)$ and first
derivative of modulus $\gtrsim R+N|x|$ in \eqref{eq:nonstat}.
Apply van der Corput and integration by parts, respectively.

For $j=0$ subtract the Schwartz kernel $K^s_{0,0}$. On the support of
$\vartheta$, all derivatives of $e^{it2^{k\alpha}|\eta|^\alpha}-1$
are $O(2^{k\alpha})$ for $k\leqslant1$ and $|t|\leqslant1$.
A dyadic partition and integration by parts give, for $B>1+m+\alpha$,
\[
 |\partial_x^m(K^s_{0,t}-K^s_{0,0})(x)|
 \lesssim_B\sum_{k\leqslant1}2^{k(1+m+\alpha)}(1+2^k|x|)^{-B}
 \lesssim (1+|x|)^{-1-m-\alpha}.\qedhere
\]
\end{proof}

\begin{proof}[Proof of Proposition~\ref{th:main}]
For $2\leqslant p\leqslant3$ let $\mu$ be the image of $dw$ on a measurable
subset of $\R$ by a measurable map $w\mapsto(x,t)$ with
\begin{equation}\label{eq:graph}
 |t|\leqslant R,\quad ax+bt=w,\quad |a|\leqslant C_*,
 \quad c_*\leqslant |b-a\phi'(\xi)|\leqslant C_*\quad (|\xi|\leqslant3).
\end{equation}
Since $|b|\lesssim1$, projection gives $\mu(Q)\lesssim\ell(Q)$ for all squares.
Uniformly over these graphs, the phases above and nonzero $f\in L^p$
with $\supp\widehat f\subset[-1,1]$, we claim
\begin{equation}\label{eq:chart}
 \mathcal C_p(R):=\sup_{\phi,\mu,f}\|\V f\|_{L^p(d\mu)}/\|f\|_p
 \lesssim_{\eps,p} R^{1/(2p)+\eps}\qquad(R\geqslant1).
\end{equation}
For $f$ as in \eqref{eq:chart}, write $\V f=\V\psi_0(D_x)f$
with a smooth cutoff $\psi_0$ equal to one near $[-1,1]$ and supported
in $[-9/8,9/8]$. Partition the line into intervals $Q$ of length $R$.
Over $Q$ use $G=\psi_0(D_x)(\ind_{CQ} f)$, so
$\|G\|_p+R^{1/p-1/2}\|G\|_2\lesssim\|f\|_{L^p(CQ)}$.
For $x\in Q$, $y\notin CQ$ and $C$ large the kernel of $\V\psi_0(D_x)$
is $O_N(|x-y|^{-N})$ by integration by parts since
$|x-y+t\phi'(\xi)|\gtrsim|x-y|\gtrsim R$. By H\"older and the mass bound,
\begin{equation}\label{eq:tail}
 \|\V(f-G)\|_{L^p(x\in Q,d\mu)}
 \lesssim_N R^{1-N}\sum_{Q'}(1+\dist(Q,Q')/R)^{-N}\|f\|_{L^p(Q')}.
\end{equation}
This sums in $\ell^p(Q)$ by Young's inequality for $N>1$. Since
\[
 \|\V G\|_{L^p(x\in Q,d\mu)}\lesssim R^{1/p}\|\V G\|_\infty
 \lesssim R^{1/p}\|G\|_2\lesssim R^{1/2}\|f\|_{L^p(CQ)},
\]
bounded overlap gives $\mathcal C_p(R)\lesssim R^{1/2}$.

Put $K=\sqrt R$, $P_I=\ind_I(D_x)$. Take $0<D<\eps$,
$0<\sigma<\min(\eps/500,1/100)$ and obtain $\gamma<\sigma/2$ and
length exponent $\widetilde b$ from Proposition~\ref{th:core}. For
$0<b'<\widetilde b/2$ test dyadic intervals $I\subset[-2,2)$ by
\begin{equation}\label{eq:tests}
 |\V P_I G|\leqslant |I|^\sigma|\V G|,
 \qquad K^{-100}\leqslant |I|\leqslant K^{-b'} .
\end{equation}
Suppose all tests pass. A subinterval of $[-2,2)$ of length $\leqslant r$
has at most two maximal dyadic pieces per length. For a smooth test $m$
of length $r\in[K^{-1},K^{-\widetilde b}]$, integrate by parts as in
\eqref{eq:hard}. Since $\|m'\|_1\lesssim1$, \eqref{eq:tests} and Cauchy--Schwarz give
\[
 |\V m(D)G|\lesssim
 |\V G|\sum_{K^{-100}\leqslant s\leqslant r}s^\sigma
 +\|G\|_2\sum_{s<K^{-100}}s^{1/2}
 \lesssim_\sigma r^\sigma|\V G|+K^{-50}\|G\|_2
\]
with dyadic $s$. Thus for $|\V G|\geqslant K^{-5}\|G\|_2>0$,
\begin{equation}\label{eq:passing}
 \frac{|\V m(D)G|}{r^\gamma|\V G|}
 \lesssim_\sigma K^{-\widetilde b(\sigma-\gamma)}+K^{-45+\gamma}=o(1).
\end{equation}
Apply \eqref{eq:BD} on $O(1)$ half-open $K^2$-squares to $\mu/C$, estimating smaller
values trivially. On the passing set above $Q$, H\"older and $p\leqslant3$ give
\[
 \|\V G\|_{L^p(\mathrm{passing},d\mu)}
 \lesssim K^{D/2+2/p-2/3}\|G\|_2
 \lesssim K^{D/2+1/3}\|f\|_{L^p(CQ)} .
\]

For a failed test take $r=|I|$, $\nu=\operatorname{mid}I$,
$l=2\max(r,K^{-1})$ and $\Phi=\phi_{\nu,1/l}$. Since $I$ meets
$\supp\widehat G$, $|\nu|+3l\leqslant3$ for large $K$. Make the change
\begin{equation}\label{eq:normal}
 X=l(x+t\phi'(\nu)),\qquad T=l^2 t,\qquad
 w'=l^2w=alX+(b-a\phi'(\nu))T .
\end{equation}
For $g_I(X)=e^{-i\nu X/l}(P_I G)(X/l)$ we have
$\supp\widehat g_I\subset[-1/2,1/2]$ and
\[
 b-a\phi'(\nu)-al\Phi'(\xi)=b-a\phi'(\nu+l\xi),\qquad
 |\V P_I G|=|V_\Phi g_I(X,T)|.
\]
Thus the hypotheses of \eqref{eq:chart} persist. Since $dw'=l^2dw$,
\[
 \|\V P_I G\|_{L^p(d\mu)}\leqslant l^{-2/p}\mathcal C_p(l^2R)\|g_I\|_p
 =l^{-1/p}\mathcal C_p(l^2R)\|P_I G\|_p .
\]
For disjoint intervals of equal length use smooth cutoffs $\psi_I$ adapted
to $2I$ and equal to one on $I$. Bounded overlap gives an $\ell^2(L^2)$
bound and kernel scaling an $\ell^\infty(L^\infty)$ bound. Interpolation
and the interval multiplier theorem give, for $2\leqslant p<\infty$,
\begin{equation}\label{eq:interval}
 \sum_I\|P_I G\|_p^p\lesssim_p\sum_I\|\psi_I(D_x)G\|_p^p\lesssim_p\|G\|_p^p .
\end{equation}
At each length sum the failed tests in $\ell^p$. Summing over $Q$ with
\eqref{eq:tail} and bounded overlap of $CQ$ gives
\[
 \mathcal C_p(R)\lesssim_p K^{D/2+1/p}
 +\sum_r r^{-\sigma}l^{-1/p}\mathcal C_p(l^2R).
\]
Here $r$ ranges over the dyadic lengths in \eqref{eq:tests}. Put
$\mathcal A(T)=\sup_{1\leqslant R\leqslant T}R^{-1/(2p)-\eps}\mathcal C_p(R)$,
finite by the preliminary bound. For large $R\leqslant T$, $4\leqslant l^2R<R$.
After division by $R^{1/(2p)+\eps}$ the coefficient of $\mathcal A(T)$ satisfies
\[
 \sum_r r^{-\sigma}l^{2\eps}
 \lesssim_\eps K^{-b'(2\eps-\sigma)}+(\log K)K^{100\sigma-2\eps}=o(1)
\]
by splitting at $r=K^{-1}$. Thus $\mathcal A(T)\leqslant C_{\eps,p}
+\mathcal A(T)/2$, proving \eqref{eq:chart}.

For $\phi=|\cdot|^\alpha$ write $\chi=\sum_\nu\chi_\nu$ using finitely many
smooth pieces supported in $[\nu-l,\nu+l]$ with $0<l\leqslant|\nu|/6$.
Take $a=1$, $b=0$ and choose $t(x)$ measurably to maximize the modulus on
a finite nonempty $F\subset[-R,R]$. After \eqref{eq:normal} the phases
have uniform bounds and $|\phi'(\nu+l\xi)|\asymp_\alpha1$ for $|\xi|\leqslant3$.
By \eqref{eq:chart}, with $l$ fixed on each piece,
\[
 \Big\|\max_{t\in F}|U_t\chi(D)g|\Big\|_3
 \leqslant\sum_\nu l^{-1/3}\mathcal C_3(\max\{1,l^2R\})\|\chi_\nu(D)g\|_3
 \lesssim_{\eps,\alpha,\chi} R^{1/6+\eps}\|g\|_3 .
\]
Exhausting a countable dense set of times gives \eqref{eq:main} by
continuity and monotone convergence. For $s>\alpha/6$ choose
$0<\eps<s/\alpha-1/6$. For dyadic $N\geqslant2$, use \eqref{eq:main}
with $R=\max\{2,N^\alpha\}$ and dilate by $(Nx,N^\alpha t)$ to obtain
\[
 \|\mathcal M J^{-s}\chi(D/N)g\|_3
 \lesssim N^{\alpha(1/6+\eps)-s}\|g\|_3 ,
\]
Indeed, cutting $(N^{-2}+\xi^2)^{-s/2}$ off smoothly to $1/4\leqslant|\xi|\leqslant4$
without changing it on $\supp\chi$ gives a uniformly bounded $L^3$ multiplier.
Sum with $\chi=\vartheta$ and use \eqref{eq:kernelzero} for $P_0$ to obtain \eqref{eq:full}.

Finally take $\chi(\xi_0)\ne0$, $v=\phi'(\xi_0)$, and a smooth probability
density $\psi$ supported on $[-\delta,\delta]$. Put
\[
 g_R(x)=e^{ix\xi_0}\int e^{ix\eta/\sqrt R}\psi(\eta)\,d\eta,
 \qquad \|g_R\|_3=C_\psi R^{1/6}.
\]
For $|x|\leqslant|v|R$ take $t=-x/v$. The linear phase cancels and
the Taylor remainder is $O(|t|\delta^2/R)$. Hence for small fixed $\delta$,
\[
 |U_t\chi(D)g_R(x)|\geqslant|\chi(\xi_0)|-O(\delta+\delta^2)
 \gtrsim_\chi 1,\qquad
 \Big\|\sup_{|t|\leqslant R}|U_t\chi(D)g_R|\Big\|_3
 \gtrsim R^{1/3}\asymp R^{1/6}\|g_R\|_3.\qedhere
\]
\end{proof}

\section{\texorpdfstring{Proof of Theorem~\ref{th:max}}{Proof of Theorem 1.2}}\label{sec:suff}

\subsection{\texorpdfstring{Sufficiency in Theorem~\ref{th:max}}{Sufficiency in Theorem 1.2}}\label{subsec:suff}

For a measurable $T:\R\to[-1,1]$ write $\mathcal U_T f(x)=U_{T(x)}f(x)$.
If $F_n$ increase through finite nonempty subsets with dense union in
$[-1,1]$, measurable maximizers $T_n(x)\in F_n$ give, for $f\in\mathscr S(\R)$,
\[
 |\mathcal U_{T_n}f(x)|=\max_{t\in F_n}|U_tf(x)|\uparrow\mathcal M f(x).
\]
It suffices to bound $\mathcal U_T$ uniformly in $T$. Use the projections
$P_j$ and symbols $\chi_j$ of Lemma~\ref{lem:kernel}.
For $2\leqslant p<\infty$, $p\ne3$, put $q=p'$ and let $s\geqslant0$.
For $j\geqslant1$ write $N=2^j$, $R=N^\alpha$, and set
\[
 l=2^{-\lfloor(1-\alpha)j\rfloor},\qquad
 B_j=\mathcal U_T P_jJ^{-s}=N^{-s}\mathcal U_T\chi_j(D/N).
\]
Localize at the propagation length $l$. For dyadic $Q$ and large fixed $C$ set
\[
 S_jg=\sum_{|Q|=l}\ind_Q B_j(\ind_{CQ}g),\qquad
 d_j=\begin{cases}l,&2\leqslant p<3,\\ N^{-1},&3<p<\infty.\end{cases}
\]
For $x\in Q$, $y\notin CQ$ and $\xi\in\supp\vartheta$, put
$\Phi(\xi)=N(x-y)\xi+RT(x)|\xi|^\alpha$. Since $R\leqslant Nl<2R$, we have
$N|x-y|\gtrsim CR$. Thus for $C$ sufficiently large,
\[
 |\partial_\xi\Phi(\xi)|\geqslant N|x-y|-C_\alpha R\gtrsim N|x-y|.
\]
Eleven integrations by parts and Young's inequality give
\[
 \|B_j-S_j\|_{p\to p}\lesssim N^{-s}\int_R^\infty v^{-11}\,dv
 \lesssim R^{-10}.
\]

It suffices to find $0<\eps<1$ such that
for every $|h|\leqslant\ind_E$, $|E|<\infty$,
\begin{equation}\label{eq:joint}
 X_{j,Q}(h)=\frac{\|S_j^*(h\ind_Q)\|_q^q}{d_j},\qquad
 \sum_{j,Q}d_j\big(X_{j,Q}^{1-\eps}+X_{j,Q}^{1+\eps}\big)\lesssim |E|.
\end{equation}
Indeed, let $h\in L^q$ have finitely many nonempty levels
$E_i=\{2^i\leqslant|h|<2^{i+1}\}$ and put $h_i=2^{-i-1}h\ind_{E_i}$.
For fixed $j,Q$ let $\mathcal G_a=\{i:2^a\leqslant X_{j,Q}(h_i)<2^{a+1}\}$,
$a\in\Z$. Within each group the sum of $2^i$ is at most twice its
largest term. By H\"older in $a$ with $\sum_a2^{-\eps|a|/(q-1)}<\infty$,
\[
 \|S_j^*(h\ind_Q)\|_q^q
 \lesssim d_j\Big(\sum_a2^{a/q}\sum_{i\in\mathcal G_a}2^i\Big)^q
 \lesssim_\eps d_j\sum_a2^{a+\eps|a|}\sum_{i\in\mathcal G_a}2^{iq}.
\]
For $i\in\mathcal G_a$ we have $2^{a+\eps|a|}\leqslant
X_{j,Q}(h_i)^{1-\eps}+X_{j,Q}(h_i)^{1+\eps}$.
By bounded overlap of $CQ$ at each scale and \eqref{eq:joint},
\[
 \sum_j\|S_j^*h\|_q^q\lesssim\sum_{j,Q}\|S_j^*(h\ind_Q)\|_q^q
 \lesssim_\eps\sum_i2^{iq}|E_i|\lesssim\|h\|_q^q.
\]
The error estimate and density give the same bound for $B_j^*$.
Since $B_j^*h$ has Fourier support in $N\supp\vartheta$, Littlewood--Paley gives
\[
 \Big\|\sum_{j=1}^n B_j^*h\Big\|_q^q
 \lesssim\int\Big(\sum_{j=1}^n|B_j^*h|^2\Big)^{q/2}
 \leqslant\sum_{j=1}^n\|B_j^*h\|_q^q .
\]
Duality, the low frequency kernel bound \eqref{eq:kernelzero}
and Fatou's lemma as $n\to\infty$ give $\|\mathcal U_T f\|_p\lesssim\|J^sf\|_p$.

\begin{proposition}\label{th:small}
For $2\leqslant p<3$,
\[
 \|\mathcal M f\|_p\lesssim_{\alpha,p}\|J^{\alpha/(2p)}f\|_p.
\]
\end{proposition}

To remove the loss in \eqref{eq:chart}, keep $\phi,\mu$ as in
\eqref{eq:graph} and write $P_I=\ind_I(D)$. We use the same integral formula
for $\V f$ whenever $\supp\widehat f\subset(-3,3)$. For $\psi\in C_c^\infty((-3,3))$,
\begin{equation}\label{eq:brkernel}
 K_\psi(x,t)=\int e^{i(x\xi+t\phi(\xi))}|\psi(\xi)|^2\,d\xi,\qquad
 |K_\psi(x,t)|\lesssim_\psi (1+|x|+|t|)^{-1/2}.
\end{equation}
For $|x|\leqslant2(1+C_1)|t|$ use the second derivative test, and otherwise
integrate by parts. Fix $\psi$ equal to one on $[-3/2,3/2]$. The $TT^*$ kernel
of $\V\psi(D)$ is a constant multiple of $K_\psi(z-z')$.
For $z=(x,t),z'=(x',t')\in\supp\mu$ put $u=|z-z'|$ and $C=8(1+C_1)$.
Since $|t-t'|\leqslant2R$, for $u\geqslant CR$ we have
\[
 |x-x'+(t-t')\phi'(\xi)|\geqslant u-2R(1+C_1)\geqslant 3u/4 .
\]
Three integrations by parts give $|K_\psi(z-z')|\lesssim u^{-3}$ there.
By \eqref{eq:brkernel} and $\mu(B(z,r))\lesssim r$, summing over dyadic annuli gives
\[
 \sup_{z\in\supp\mu}\int |K_\psi(z-z')|\,d\mu(z')
 \lesssim 1+\sum_{1\leqslant 2^j<CR}2^{j/2}
             +\sum_{2^j\geqslant CR}2^{-2j}
 \lesssim R^{1/2}.
\]
Since $K_\psi(-z)=\overline{K_\psi(z)}$, Schur's test yields
\begin{equation}\label{eq:brcoarse}
 \|\V f\|_{L^2(d\mu)}\lesssim R^{1/4}\|f\|_2,\qquad
 \supp\widehat f\subset[-3/2,3/2].
\end{equation}

If $\supp\widehat f_i\subset I_i\subset[-3/2,3/2]$, $\dist(I_1,I_2)\geqslant c>0$
and $|I_1|=r\leqslant1$, then
\begin{equation}\label{eq:thinpair}
 \int|\V f_1\,\V f_2|^2\,d\mu\lesssim_c r^{1/2}\|f_1\|_2^2\|f_2\|_2^2.
\end{equation}
Choose smooth cutoffs $\psi_i=1$ on $I_i$ separated by $c/2$,
adapted to lengths $r,1$ with constants depending on $c$. Apply $TT^*$
to the tensor product of $\V\psi_i(D)$ evaluated on the diagonal $(z,z)$.
For $u=|z-z'|$, the derivative $x-x'+(t-t')\phi'$ has modulus
$\gtrsim_c u$ throughout at least one support. Indeed, if it is small
at some point then $|t-t'|\gtrsim u$ and the slopes on the other support
differ by $\gtrsim c$. Integrating by parts on the first support after
rescaling by $r$, or on the second support, respectively, gives
\[
 |K_{\psi_1}K_{\psi_2}|(z-z')
 \lesssim_c r(1+ru)^{-2}(1+u)^{-1/2}+r(1+u)^{-3}.
\]
Schur's bound is $O_c(\sum_{j\geqslant0} r2^{j/2}(1+r2^j)^{-2})=O_c(r^{1/2})$.
Applying the resulting operator bound to $f_1\otimes f_2$ proves \eqref{eq:thinpair}.

\begin{lemma}\label{lem:brpair}
If $2\leqslant p<3$, $\supp\widehat f_i\subset I_i\subset[-1,1]$ and
$\dist(I_1,I_2)\geqslant1/2$, then for some $\beta_p>0$,
\begin{equation}\label{eq:telescopehyp}
 \|\min_i|\V f_i|\|_{L^p(d\mu)}
 \lesssim_p R^{1/(2p)-\beta_p}(\|f_1\|_p+\|f_2\|_p).
\end{equation}
\end{lemma}
\begin{proof}
Set $B(g_1,g_2)=\prod_{i=1}^2\V P_{I_i}g_i$. We first prove, for some $\beta>0$,
\[
 \|B(g_1,g_2)\|_{L^1(d\mu)}
 \lesssim R^{1/2-\beta}\|g_1\|_2\|g_2\|_2 .
\]
Take $f_i=P_{I_i}g_i$, $K=\sqrt R$. Over each interval $Q$ of length $R$
in a partition of $\R$, put $G_i=\psi_i(D)(\ind_{CQ}f_i)$ as in
\eqref{eq:tail}, with smooth $\psi_i=1$ on $I_i$ supported in its $1/8$-neighborhood.
Write $F_i=\V G_i$ and assume $\|G_i\|_2=1$ by homogeneity.
Apply \eqref{eq:tests} to $G_1$ with $0<D<1/6$, $0<\sigma<1/100$,
$\gamma<\sigma/2$ and the corresponding $b'$. On the passing set $E$
over $Q$, \eqref{eq:passing}, \eqref{eq:BD} and \eqref{eq:brcoarse} give
\[
 \int_E|F_1 F_2|\,d\mu
 \leqslant\mu(E)^{1/6}\|F_1\|_{L^3(E,d\mu)}\|F_2\|_{L^2(d\mu)}
 \lesssim K^{5/6+D/2}.
\]
On the set $E_r$ failing at length $r$, use \eqref{eq:thinpair}
and orthogonality to obtain
\begin{align*}
 \int_{E_r}|F_1 F_2|\,d\mu
 &\leqslant r^{-\sigma}\mu(E_r)^{1/2}
 \Big(\sum_{|I|=r}\|\V P_I G_1\,F_2\|_{L^2(d\mu)}^2\Big)^{1/2}\\
 &\lesssim K r^{1/4-\sigma}
 \Big(\sum_{|I|=r}\|P_I G_1\|_2^2\Big)^{1/2}
 \leqslant K r^{1/4-\sigma}.
\end{align*}
In \eqref{eq:thinpair} intersect $I$ with the $1/8$-neighborhood of $I_1$.
The resulting interval has length at most $r$ and distance at least $1/4$
from the $1/8$-neighborhood of $I_2$. Summing over dyadic
$r\leqslant K^{-b'}$ gives the local bound with
$2\beta=\min(1/6-D/2,b'(1/4-\sigma))$. Restore the factor
$\|G_1\|_2\|G_2\|_2$ and sum by Cauchy--Schwarz in $Q$.
Terms containing a tail cost $O(R^{-2}\|f_1\|_2\|f_2\|_2)$ by
\eqref{eq:tail} and \eqref{eq:brcoarse}.

By \eqref{eq:chart} and the interval multiplier bound,
\[
 \|B(g_1,g_2)\|_{L^{3/2}(d\mu)}
 \lesssim_\eps R^{1/3+2\eps}\|g_1\|_3\|g_2\|_3 .
\]
For $1/p=(1-\theta)/2+\theta/3$, $0\leqslant\theta<1$, choose
$\eps>0$ so that $2\beta_p=(1-\theta)\beta-2\theta\eps>0$.
Bilinear interpolation gives
\[
 \|\min_i|\V f_i|\|_{L^p(d\mu)}^2
 \leqslant \|B(f_1,f_2)\|_{L^{p/2}(d\mu)}
 \lesssim_p R^{1/p-2\beta_p}\|f_1\|_p\|f_2\|_p .\qedhere
\]
\end{proof}

\begin{proposition}\label{prop:brband}
For $2\leqslant p<3$ and $R\geqslant1$ we have
$\mathcal C_p(R)\lesssim_p R^{1/(2p)}$. For smooth cutoffs $\psi$
in a fixed compact annulus with bounded smooth seminorms,
\begin{equation}\label{eq:entprem}
 \Big\|\sup_{|t|\leqslant R}|U_t\psi(D)f|\Big\|_p
 \lesssim R^{1/(2p)}\|f\|_p .
\end{equation}
\end{proposition}
\begin{proof}
Take $R\geqslant4$ by \eqref{eq:chart}. At the $j$th bisection of
$[-1,1]$ number the intervals $I_k$ from left to right. Put
$r_j=2^{1-j}$, $u_k=\V P_{I_k}f$ and, with empty maxima zero,
\[
 M_j=\max_{0\leqslant b-a\leqslant1}\Big|\sum_{k=a}^bu_k\Big|,
 \qquad D_j=\max_{2\leqslant b-a\leqslant3}\min(|u_a|,|u_b|).
\]
Among the at most four children attaining $M_{j-1}$, those exceeding
$D_j$ in modulus lie in one adjacent pair. Thus $M_{j-1}\leqslant M_j+4D_j$.
Stop at the first $J$ with $r_J\leqslant R^{-1/2}$. For $2\leqslant j\leqslant J$
enclose each pair in $D_j$ in four consecutive intervals.
Rescale about their common block center by $l=2r_j$ as in
\eqref{eq:normal}. The rescaled intervals have distance at least $1/2$,
$l^2R\geqslant4^{J-j}$ and each interval occurs in at most four pairs.
By \eqref{eq:telescopehyp}, $dw'=l^2dw$ and \eqref{eq:interval},
\[
 \|D_j\|_{L^p(d\mu)}^p
 \lesssim_p l^{-1}(l^2R)^{1/2-p\beta_p}\sum_k\|P_{I_k}f\|_p^p
 \lesssim_p R^{1/2}4^{-(J-j)p\beta_p}\|f\|_p^p .
\]
At $J$ use \eqref{eq:chart} on blocks containing each terminal interval.
Since $1\leqslant l^2R\leqslant4$, we obtain
$\|M_J\|_{L^p(d\mu)}^p\lesssim_p l^{-1}\sum_k\|P_{I_k}f\|_p^p$.
Hence for $\supp\widehat f\subset[-1,1]$,
\[
 \|\V f\|_{L^p(d\mu)}
 \leqslant\|M_J\|_{L^p(d\mu)}+4\sum_{j=2}^J\|D_j\|_{L^p(d\mu)}
 \lesssim_p R^{1/(2p)}\Big(1+\sum_{n\geqslant0}4^{-n\beta_p}\Big)\|f\|_p.
\]
Apply the finite annular partition of Section~\ref{sec:cubic} for \eqref{eq:entprem}.
\end{proof}

\begin{proof}[Proof of Proposition~\ref{th:small}]
Use \eqref{eq:joint} with $s=\alpha/(2p)$, $d_j=l$.
Take $p<p_0<3$, $q_0=p_0'$ and
\[
 \frac1q=\frac{1-\theta}{q_0}+\frac\theta2,\qquad
 \frac1b=\frac1q+\frac\theta4,\qquad 0<\theta\leqslant1 .
\]
For $A_j=R^{1/(2p)}B_j=\mathcal U_T\chi_j(D/N)$, dilation by
$(Nx,Rt)$ and \eqref{eq:entprem} give $\|R^{-1/(2p_0)}A_j^*\|_{q_0\to q_0}\lesssim1$.
With $u=x/l$, $du=dx/l$, the kernel of $R^{-1/2}A_jA_j^*$ relative to $du'$ is
\[
 K(u,u')=\frac{Nl}{2\pi\sqrt R}\int
  e^{i[Nl(u-u')\xi+R(T(x)-T(x'))|\xi|^\alpha]}|\chi_j(\xi)|^2\,d\xi .
\]
Thus for $|T(x)-T(x')|\leqslant\delta$, $R^{-1}\leqslant\delta\leqslant2$,
\begin{equation}\label{eq:entkernel}
 |K(u,u')|\lesssim W_\delta(u-u'),\qquad
 W_\delta(v)=|v|^{-1/2}(1+|v|/\delta)^{-2}.
\end{equation}
Indeed, write $v=u-u'$. By \eqref{eq:brkernel} on each half annulus
in the first case and three integrations by parts in the second,
\[
 |K(u,u')|\lesssim\sqrt R
 \begin{cases}
 (1+R|v|)^{-1/2},& |v|\leqslant C\delta,\\
 (R|v|)^{-3},&|v|>C\delta.
 \end{cases}
\]
For $\delta=2$ the Hardy--Littlewood--Sobolev inequality gives
\[
 \|R^{-1/4}A_j^*h\|_{L^2(du)}^2\lesssim
 \iint\frac{|h(lu)h(lu')|}{|u-u'|^{1/2}}\,du\,du'
 \lesssim\|h\|_{L^{4/3}(du)}^2 .
\]
Since $1/b=(1-\theta)/q_0+3\theta/4$ and $1/(2p)=(1-\theta)/(2p_0)+\theta/4$,
interpolation yields, for $\supp h\subset Q$,
\begin{equation}\label{eq:entb}
 S_j^*h=\ind_{CQ}R^{-1/(2p)}A_j^*h,\qquad
 \|S_j^*h\|_{L^q(du)}\lesssim\|h\|_{L^b(du)} .
\end{equation}

Let $|h|\leqslant\ind_E$, $\nu=\ind_E\,dx$. Thus
$X_{j,Q}\lesssim(\nu(Q)/l)^{q/b}\leqslant C_0$. We show that for $0<\lambda\leqslant C_0$,
\begin{equation}\label{eq:entdist}
 \sum_{X_{j,Q}>\lambda}|Q|
 \lesssim\lambda^{-b/q}\log^2(2C_0/\lambda)|E|.
\end{equation}
Partition $[-1,1]$ into intervals of length $2^{-d}$, $d\geqslant1$,
with preimages $D_i$ under $T$. Set $k=3d$, $q_i(Q)=\nu(Q\cap D_i)/\nu(Q)$.
For descendants $P$ of $Q$ at depth $k$, define the exceptional set and conditional entropy by
\[
 S_Q=\bigcup_{P,i:\ q_i(P)>2q_i(Q)}(P\cap D_i),\qquad
 H_m=-\sum_{|Q|=2^{-m}}\nu(Q)\sum_i q_i(Q)\log q_i(Q).
\]
Omit null cells and terms with $q_i(Q)=0$. Set $0\log0=0$. The identity $\sum_P\nu(P)q_i(P)=\nu(Q)q_i(Q)$ and
$F(x)=x\log x-x+1\gtrsim x\ind_{\{x>2\}}$ yield
\[
 H_m-H_{m+k}
 =\sum_{|Q|=2^{-m}}\sum_{P,i}\nu(P)q_i(Q) F(q_i(P)/q_i(Q))
 \gtrsim\sum_{|Q|=2^{-m}}\nu(S_Q).
\]
Each length $l$ occurs $O_\alpha(1)$ times. Since $0\leqslant H_m\leqslant(d+1)|E|\log2$,
\begin{equation}\label{eq:entcar}
 \sum_{j,Q}\nu(S_Q)\lesssim_\alpha
 \sum_{m\geqslant0}(H_m-H_{m+k})
 \leqslant\sum_{m=0}^{k-1}H_m\lesssim kd|E|.
\end{equation}

For $j\geqslant d/\alpha$ set $h_i=h\ind_{(Q\setminus S_Q)\cap D_i}$.
By \eqref{eq:entkernel}, equal and adjacent $P,P'$ contribute at most
$C\|h_i\|_{L^2(du)}^2\int_{|v|\leqslant2^{1-k}}|v|^{-1/2}dv$
to $\|R^{-1/4}A_j^*h_i\|_{L^2(du)}^2$. On the other pairs $W_{2^{-d}}$
varies by a bounded factor. Averaging there and using
\[
 \int_P|h_i|\,dx\leqslant2q_i(Q)|P|,\qquad
 \int_\R W_{2^{-d}}(v)\,dv\lesssim 2^{-d/2},
\]
we obtain
\[
 \|R^{-1/4}A_j^*h_i\|_{L^2(du)}^2
 \lesssim 2^{-k/2}\|h_i\|_{L^2(du)}^2+2^{-d/2}q_i(Q)^2.
\]
Hence, for $H=\sum_i h_i$, Cauchy--Schwarz gives
\[
 \|R^{-1/4}A_j^*H\|_{L^2(du)}
 \lesssim 2^{d/2-k/4}+2^{-d/4}\sum_iq_i(Q)\lesssim2^{-d/4}.
\]
Since $\|H\|_{L^{q_0}(du)}\leqslant1$, H\"older on the first term and
\eqref{eq:entb} on the second give
\begin{align*}
 X_{j,Q}^{1/q}
 &\leqslant\|S_j^*H\|_{L^q(du)}+\|S_j^*(h\ind_{S_Q})\|_{L^q(du)}\\
 &\leqslant C\|R^{-1/(2p_0)}A_j^*H\|_{L^{q_0}(du)}^{1-\theta}
       \|R^{-1/4}A_j^*H\|_{L^2(du)}^\theta + C(\nu(S_Q)/l)^{1/b}\\
 &\leqslant C2^{-d\theta/4}+C(\nu(S_Q)/l)^{1/b}.
\end{align*}
Omit the $q_0$ factor when $p=2$.
Take the least $d\geqslant1$ with $C2^{-d\theta/4}\leqslant\lambda^{1/q}/2$.
Then $d\lesssim_p\log(2C_0/\lambda)$. By \eqref{eq:entb} for the smaller $j$,
\[
 X_{j,Q}>\lambda\quad\Longrightarrow\quad
 \lambda^{b/q}|Q|\lesssim
 \begin{cases}
 \nu(Q),&j<d/\alpha,\\
 \nu(S_Q),&j\geqslant d/\alpha .
 \end{cases}
\]
Summation and \eqref{eq:entcar} give \eqref{eq:entdist} since $k=3d$.
For $0<\eps<1-b/q$ we obtain \eqref{eq:joint} by layer integration,
\[
 \sum_{j,Q}|Q|\big(X_{j,Q}^{1-\eps}+X_{j,Q}^{1+\eps}\big)
 \lesssim |E|\int_0^{C_0}\lambda^{-\eps-b/q}
 \log^2(2C_0/\lambda)\,d\lambda\lesssim_\eps |E|.\qedhere
\]
\end{proof}

\begin{proposition}\label{th:large}
For $3<p<\infty$ and $\sigma(p)=1/2-1/p$,
\[
 \|\mathcal M f\|_p\lesssim_{\alpha,p}\|J^{\alpha\sigma(p)}f\|_p.
\]
\end{proposition}

For the graph \eqref{eq:graph} and $\supp\widehat G\subset[-9/8,9/8]$,
let $F$ in a square of side $K^2$ pass the tests \eqref{eq:tests}
with $\sigma=2e$, $0<e<1/200$. For each $\eps>0$ we can choose $b'>0$
so that
\begin{equation}\label{eq:brmass}
 \int_F |\V G|\,d\mu\lesssim_{\eps,e}K^\eps\mu(F)^{2/3}\|G\|_2 .
\end{equation}
Indeed, center time by a unitary multiplier commuting with $P_I$.
Use \eqref{eq:passing} and \eqref{eq:BD} with $0<D<2\eps$, $\gamma<e$
and H\"older above height $K^{-5}\|G\|_2$. Below this height use
$\mu(F)\lesssim K^2$.

\begin{lemma}\label{lem:brweight}
For $3<p\leqslant4$ set $\sigma=\sigma(p)$, $\lambda=(1/3-1/p)/2$,
$A=2/3+\lambda$ and $\theta=(1/6-\lambda/2)/\sigma$.
Suppose $m=\mu(E)>0$ and
$\max(\diam(\mathrm{proj}_x E),\diam(\supp g))\leqslant C_{\rm loc}R$.
For smooth cutoffs $\chi$ supported in $[-1,1]$,
\begin{equation}\label{eq:brweight}
 \int_E|\V\chi(D)g|\,d\mu\lesssim\min(m,m^A)\,D_R(g),\qquad
 D_R(g)=\|g\|_2^{1-\theta}(R^\sigma\|g\|_p)^\theta.
\end{equation}
The bound is uniform for fixed $C_{\rm loc}$ and bounded cutoff seminorms.
\end{lemma}
\begin{proof}
Include among the cutoffs a fixed $\psi$ equal to one on $[-1/2,1/2]$,
and enlarge $C_{\rm loc}$ beyond $10+8\|\phi''\|_\infty$ uniformly over the
phase class. Normalize $\|g\|_2=1$. Then $D_R(g)\gtrsim1$ by H\"older
and $\|\V\chi(D)g\|_\infty\lesssim1$. Thus the best uniform constant
$\mathfrak C(M)$ for $0<m\leqslant M$ is finite. We induct for large $m$,
noting $m\lesssim R$ by graph growth.

Put $K=m^{3/4}$, $L=K^2$, $e=\lambda/1000$ and take $b'$ from
\eqref{eq:brmass} with $\eps=\lambda$. Let $\mathcal A$ consist of
$\chi$ and $\chi\ind_J$ for the dyadic intervals in \eqref{eq:tests}.
Partition the plane into squares $B$ of side $L$, treating the nine
residue classes modulo three separately. In one class write $E_B=E\cap B$,
$m_B=\mu(E_B)>0$. For each measurable choice of $a_z\in\mathcal A$
and $h$ with $|h(z)|\leqslant1$, define $w_B\in L^2$ by
\[
 \langle F,w_B\rangle=\int_{E_B}\V a_z(D)F(z)\overline{h(z)}\,d\mu(z).
\]
For $B\ne B'$ in one class, $|z-z'|\geqslant L$ on $B\times B'$.
The derivative tests in \eqref{eq:brkernel} apply to
$a_z\overline{a_{z'}}$ by uniform bounded variation. Hence
\[
 \|w_B\|_2\lesssim m_B,\qquad
 |\langle w_B,w_{B'}\rangle|
 \lesssim\iint_{E_B\times E_{B'}}|z-z'|^{-1/2}\,d\mu(z)d\mu(z')
 \leqslant L^{-1/2}m_Bm_{B'} .
\]

Start with $F=g$ in each residue class. At every step choose any pair
$(B,w_B)$ among all boxes in the class and all admissible tests for which
$|\langle F,w_B\rangle|>m_B m^{-1/3}$. A box may recur with a different test.
Stop if no such pair exists. Otherwise subtract $aw_B$ with
$a=\langle F,w_B\rangle/\|w_B\|_2^2$. Then
\[
 \|F\|_2^2-\|F-aw_B\|_2^2
 =\frac{|\langle F,w_B\rangle|^2}{\|w_B\|_2^2}
 \geqslant\max\{c m^{-2/3},|a|m_Bm^{-1/3}\}.
\]
After $O(m^{2/3})$ steps we have
\[
 g=F+\sum_Bg_B,\qquad \sum |a|m_B\leqslant m^{1/3},\qquad
 \sup_{w_B}|\langle F,w_B\rangle|\leqslant m_Bm^{-1/3}\quad\text{for every }B,
\]
where $g_B$ collects all terms removed for $B$. The bounds for distinct boxes give
\begin{align*}
 \sum_B\|g_B\|_2^2 &\leqslant\|g-F\|_2^2+O(L^{-1/2}m^{2/3})\lesssim1,\\
 \int_{E_B}\max_{a\in\mathcal A}|\V a(D)(g-g_B)|\,d\mu
 &=\sup_{w_B}|\langle g-g_B,w_B\rangle|
 \lesssim m_B(m^{-1/3}+L^{-1/2}m^{1/3}).
\end{align*}
For the equality choose the first maximizing multiplier in the finite family
$\mathcal A$ pointwise. For its output $u$ take $h=u/|u|$ where $u\ne0$ and $h=0$ elsewhere.
Let $F_B$ be the set in $E_B$ passing the tests for $\chi(D)g_B$.
By \eqref{eq:brmass} and Cauchy--Schwarz,
\[
 \sum_B\int_{F_B}|\V\chi(D)g_B|\,d\mu
 \lesssim K^\lambda\Big(\sum_Bm_B^{4/3}\Big)^{1/2}
                 \Big(\sum_B\|g_B\|_2^2\Big)^{1/2}
 \lesssim m^{2/3+3\lambda/4}.
\]
On $E_B\setminus F_B$ a test fails, with $|J|^{-2e}\leqslant K^{200e}$.
Applying the bound for $g-g_B$ to $\chi$ and $\chi\ind_J$ gives
\[
 \begin{aligned}
 \sum_B\int_{E_B}|\V\chi(D)g|\,d\mu
 &\lesssim m^{2/3+3\lambda/4}+K^{200e}m^{2/3}\\
 &\quad+\sum_B\int_{E_B\setminus F_B}\max_J
 |J|^{-2e}|\V P_J\chi(D)g|\,d\mu.
 \end{aligned}
\]
The first two terms are $O(m^A)$ since $K^{200e}=m^{3\lambda/20}$.

Fix $r=|J|$ and at each remaining point select a maximizing $J$ for
$|\V u_J|$, $u_J=P_J\chi(D)g$, among intervals of this length meeting
$\supp\chi$. With $\nu$ the midpoint of $J$, put
\[
 h=2\max(r,m^{-1/4}),\quad W=hR,\quad R'=h^2R\gtrsim m^{1/2}.
\]
Partition by $i=(J,H)$ according as $J$ was chosen and
$x+t\phi'(\nu)$ lies in the grid interval $H$ of length $W$. Write
$E_i$ for these sets, $m_i=\mu(E_i)$, $f_i=u_J\ind_{C_{\rm loc}H}$ and
$\psi_J(\xi)=\psi((\xi-\nu)/h)$. On $E_i$ we have
\[
 |\V u_J-\V\psi_J(D)f_i|
 \lesssim h^{1/2}(1+R')^{1/2-21}\|u_J\|_2\lesssim m^{-10}.
\]
Indeed $\psi_J=1$ on $J$. For $y\notin C_{\rm loc}H$ and $d=|x+t\phi'(\nu)-y|$
the phase $(x-y)\xi+t\phi(\xi)$ at $\xi=\nu+h\eta$ has first derivative
in $\eta$ of modulus at least $hd/2$ and higher derivatives $O_k(h^2R)=O_k(hd)$.
Integrate by parts $21$ times and use Cauchy--Schwarz in $y$.

Rescale by \eqref{eq:normal} with $l=h<1/2$. Since
$|\nu|+3h\leqslant1+r/2+3h<3$, the phase and graph bounds persist.
The coordinate $X=h(x+t\phi'(\nu))$ lies in $hH$ of length $R'$,
the input $F(X)=e^{-i\nu X/h}f_i(X/h)$ is supported in $h(C_{\rm loc}H)$
and the mass is $h^2m_i\leqslant m/2$. For $b_i=\|f_i\|_2$,
$c_i=R^\sigma\|f_i\|_p$ we have
\[
 \|F\|_2=h^{1/2}b_i,\qquad (R')^\sigma\|F\|_p=h^{2\sigma+1/p}c_i
 =h^{1/2+\sigma}c_i .
\]
As $dw'=h^2dw$, induction gives
\[
 \int_{E_i}|\V\psi_J(D)f_i|\,d\mu
 \leqslant\mathfrak C(m/2)\,h^{-2+2A+1/2+\theta\sigma}
       m_i^A b_i^{1-\theta} c_i^\theta .
\]
By \eqref{eq:interval} and bounded overlap,
$\sum_i b_i^2\lesssim1$ and $\sum_i c_i^p\lesssim(R^\sigma\|g\|_p)^p$.
Since $0<\lambda\leqslant 1/24$ and $\theta\geqslant7/12$,
\[
 -\tfrac32+2A+\theta\sigma=\tfrac32\lambda,\qquad
 \eta:=1-A-\tfrac{1-\theta}2=\tfrac\theta p-\tfrac32\lambda>0.
\]
Thus H\"older and $\theta/\eta>p$ give
\[
 \sum_i m_i^A b_i^{1-\theta} c_i^\theta
 \leqslant m^A\Big(\sum_i b_i^2\Big)^{(1-\theta)/2}
          \Big(\sum_i c_i^{\theta/\eta}\Big)^\eta
 \lesssim m^A D_R(g).
\]

For $r\geqslant m^{-1/4}$ sum the geometric series in $r$, and for smaller
$r$ use $r^{-2e}\leqslant K^{200e}$. This gives
\[
 \sum_r r^{-2e}(h^{3\lambda/2}+m^{-9})
 \lesssim_\lambda K^{-b'\lambda}
 +(\log K)K^{200e}(m^{-3\lambda/8}+m^{-9})=o(1).
\]
Including the localization errors and all nine classes, the quotient
in \eqref{eq:brweight} is bounded by $C+o(1)\mathfrak C(m/2)$.
Taking $m_0$ large yields
$\mathfrak C(M)\leqslant\max(\mathfrak C(m_0),C+\mathfrak C(M/2)/2)$
for $M\geqslant m_0$, proving the lemma.
\end{proof}

\begin{proof}[Proof of Proposition~\ref{th:large}]
Use \eqref{eq:joint} with $s=\alpha\sigma(p)$ and $d_j=N^{-1}$.
For $|h|\leqslant\ind_E$ and $m=N|E\cap Q|>0$ we claim that for some $c>0$,
\begin{equation}\label{eq:bradj}
 \|S_j^*(h\ind_Q)\|_q\lesssim N^{-1/q}m^{1/q}\min(m^c,m^{-c}).
\end{equation}
For $\|g\|_p=1$ put $G=N^{-1/p}R^{-\sigma(p)}(g\ind_{CQ})(\cdot/N)$.
Then
\[
 |\langle S_jg,h\ind_Q\rangle|\leqslant
 N^{-1/q}\int_{N(E\cap Q)}|U_{RT(y/N)}\chi_j(D)G(y)|\,dy .
\]
Put $p_1=\min(p,4)$. For $u\in\{2,p_1\}$, H\"older gives
\[
 \max\big(\diam(\supp G),N|Q|\big)\lesssim R,\qquad
 \|G\|_u\lesssim R^{1/u-1/p-\sigma(p)}=R^{1/u-1/2}.
\]
Use the fixed annular partition of Section~\ref{sec:cubic}. On a piece of
center $\nu$ and radius $l_0$ with $|\nu|>3l_0$, write $\phi(\xi)=|\xi|^\alpha$,
$t=RT(y/N)$ and
\[
 X=l_0(y+t\phi'(\nu)),\quad T'=l_0^2t,\quad dw'=l_0^2dy,\quad
 R'=l_0^2R,\quad m'=l_0^2m .
\]
This is \eqref{eq:normal} with $a=1$, $b=0$. The graph bounds follow
from $|\phi'(\nu+l_0\xi)|\asymp1$ for $|\xi|\leqslant3$.
The rescaled cutoff seminorms are bounded, the diameters are $O_{l_0}(R')$
and the input norms at $u=2,p_1$ are $O_{l_0}((R')^{1/u-1/2})$.
Apply Lemma~\ref{lem:brweight} at $p_1$ and sum over the pieces. With
$A=2/3+(1/3-1/p_1)/2$ and $c=\min(1/p,1/q-A)>0$ this gives
\[
 N^{1/q}|\langle S_jg,h\ind_Q\rangle|\lesssim
 \min(m,m^A)\leqslant m^{1/q}\min(m^c,m^{-c}).
\]
For $R'<1$ the same bound follows from Cauchy--Schwarz and $m\lesssim R\lesssim_{l_0}1$.
This proves \eqref{eq:bradj}.

For $2^a\leqslant m<2^{a+1}$ we have
$X_{j,Q}\lesssim m\,2^{-cq|a|}$ by \eqref{eq:bradj}. Hence for
$0<\eps<cq/(2+2cq)$,
\[
 N^{-1}(X_{j,Q}^{1-\eps}+X_{j,Q}^{1+\eps})
 \lesssim 2^{-cq|a|/2}|E\cap Q|.
\]
For fixed $a$, select the first qualifying pair $(i,P)$ along each dyadic
branch in order of increasing $j$. The selected intervals are disjoint.
If a prime restricts to qualifying pairs,
at each $j\geqslant i$ we have
\[
 \sum_{Q\subseteq P}'|E\cap Q|
 \leqslant 2\cdot2^{(1-\alpha)(j-i)}2^{a+1-j}
 \leqslant 4\cdot2^{-\alpha(j-i)}|E\cap P|,
\]
since $|P|/l\leqslant2\cdot2^{(1-\alpha)(j-i)}$. Summing first in $j$,
then in $P$, gives $\sum_{j,Q}'|E\cap Q|\lesssim_\alpha |E|$.
Sum in $a$ to obtain \eqref{eq:joint}.
\end{proof}

\begin{proposition}\label{pr:weakinput}
Suppose $0<\sigma<\alpha/2$ and
$\|\mathcal M f\|_{2,\infty}\leqslant C_2\|J^\sigma f\|_2$.
For $1<p<2$,
\[
 \|\mathcal M f\|_p\lesssim_{\alpha,\sigma,p,C_2}\|J^s f\|_p,\qquad
 s=(2/p-1)\alpha/2+2(1-1/p)\sigma .
\]
\end{proposition}
\begin{proof}
Let $q=p'$, $\theta=2/q$, $d=\alpha/2-\sigma$, so $s-\sigma=(1-\theta)d$.
For bounded, compactly supported $g$ set
$V_jg=N^{s-\sigma}P_jJ^{-s}\mathcal U_T^*g$.
Since $\int_E |v|\leqslant2|E|^{1/2}\|v\|_{2,\infty}$ by layer integration,
duality and Plancherel with bounded overlap give
\begin{equation}\label{eq:lowenergy}
 \sum_{j\geqslant1}\|V_jg\|_2^2\lesssim
 \|J^{-\sigma}\mathcal U_T^*g\|_2^2
 \lesssim C_2^2\mathcal L(g)^2,\qquad
 \mathcal L(g)=\int_0^\infty|\{|g|>u\}|^{1/2}\,du .
\end{equation}
Let $M$ be the centered Hardy--Littlewood maximal operator. Decompose
\[
 g_h=g\ind_{\{2^{-h-1}<|T|\leqslant2^{-h}\}},\qquad
 \widetilde g_j=g-\sum_{0\leqslant h<j\alpha}g_h .
\]
Since $|T|N^\alpha\leqslant1$ on $\{\widetilde g_j\ne0\}$,
Lemma~\ref{lem:kernel} and \eqref{eq:kernelzero} give
\[
 |P_0J^{-s}\mathcal U_T^*g|
 +\sum_{j\geqslant1}|P_jJ^{-s}\mathcal U_T^*\widetilde g_j|
 \lesssim\Big(1+\sum_{j\geqslant1}2^{-js}\Big)Mg .
\]

Fix $h\geqslant0$ and for $j\alpha>h$ put
\[
 R_j=2^{j\alpha-h},\quad r_j=R_j/N,\quad a_j=|V_jg_h|,\qquad
 b_j(x)=\sup_{\rho\geqslant r_j}\frac1{2\rho}\int_{x-\rho}^{x+\rho}|g_h(y)|\,dy .
\]
Since $\alpha<1$, $b_j$ is nondecreasing in $j$. Applying \eqref{eq:station}
on $|x-y|\leqslant Cr_j$ and \eqref{eq:nonstat} with $B=2$ on successive
outer annuli gives
\begin{align}
 a_j&\lesssim N^{-\sigma}R_j^{1/2}b_j=2^{-h/2}2^{jd}b_j,\label{eq:lowcap}\\
 |V_j(g_h\ind_F)(x)|&\lesssim N^{-\sigma}R_j^{-1}b_j(x)
 \quad(\dist(x,F)\geqslant Cr_j).\label{eq:lowtail}
\end{align}
We claim that
\begin{equation}\label{eq:lowweight}
 \int\sum_{j\alpha>h}a_j^2 b_j^{q-2}\lesssim\|g_h\|_q^q.
\end{equation}
Put $\Omega_\lambda=\{Mg_h>\lambda/(1+C)\}$. If $b_j(x)>\lambda$,
then for some $\rho\geqslant r_j$,
\[
 |x-y|\leqslant Cr_j\ \Longrightarrow\quad
 \int_{|z-y|<(1+C)\rho}|g_h(z)|\,dz
 \geqslant\int_{|z-x|<\rho}|g_h(z)|\,dz>2\rho\lambda
 \ \Longrightarrow\ y\in\Omega_\lambda .
\]
Use \eqref{eq:lowenergy} on $\Omega_\lambda$ and \eqref{eq:lowtail}
off it. Since $\sum_{j\alpha>h}R_j^{-2}\lesssim_\alpha1$,
\[
 \sum_{j\alpha>h}\int_{\{b_j>\lambda\}}a_j^2
 \lesssim \mathcal L(g_h\ind_{\Omega_\lambda})^2+
       \int_{\Omega_\lambda}(Mg_h)^2 .
\]
Multiply by $\lambda^{q-3}$ and integrate. For the first term use
$\mathcal L(g_h\ind_{\Omega_\lambda})\leqslant
 \lambda|\Omega_\lambda|^{1/2}+\int_\lambda^\infty F(u)\,du$,
where $F(u)=|\{|g_h|>u\}|^{1/2}$. By Minkowski after $u=\lambda v$,
\[
 \Big\|\int_\lambda^\infty F(u)\,du\Big\|_{L^2(\lambda^{q-3}d\lambda)}
 \leqslant\int_1^\infty v^{-q/2}\,dv\,\|F\|_{L^2(u^{q-1}du)}
 \lesssim_q\|g_h\|_q^{q/2}.
\]
For the other terms, Fubini gives
\[
 \int_0^\infty\lambda^{q-3}
 \int_{\Omega_\lambda}\big(\lambda^2+(Mg_h)^2\big)\,dx\,d\lambda
 \lesssim_q\|Mg_h\|_q^q\lesssim_q\|g_h\|_q^q ,
\]
proving \eqref{eq:lowweight}.

Choose $A=C'2^{-h/2}$ by \eqref{eq:lowcap}, put $u_j=A2^{j\theta d}b_j$
and $D_0^q=\sum_{j\alpha>h}a_j^2(Ab_j)^{q-2}$.
As $u_{j+1}\geqslant2^{\theta d}u_j$ and $\theta(q-2)=2(1-\theta)$,
Cauchy--Schwarz gives for $D_0>0$
\[
 \sum_{j\alpha>h}2^{-j(s-\sigma)}a_j
 \leqslant\sum_{u_j\leqslant D_0}u_j
 +D_0^{q/2}\Big(\sum_{u_j>D_0}u_j^{2-q}\Big)^{1/2}\lesssim D_0 .
\]
If $D_0=0$ all $a_j$ vanish. By \eqref{eq:lowweight},
$\|D_0\|_q\lesssim2^{-h(1-2/q)/2}\|g_h\|_q$. Summing in $h$ gives
\[
 \Big\|\sum_{j\geqslant0}|P_jJ^{-s}\mathcal U_T^*g|\Big\|_q
 \lesssim\|Mg\|_q+\sum_{h\geqslant0}2^{-h(1-2/q)/2}\|g_h\|_q
 \lesssim\|g\|_q .
\]
Testing the sum against Schwartz functions gives the desired bound by duality.
\end{proof}

\begin{proposition}\label{th:low}
We have
\[
 \|\mathcal M f\|_p\lesssim_{\alpha,p,s}\|J^sf\|_p,\qquad
 \begin{cases}
 s>\alpha/2,&p=1\ \text{or}\ p=\infty,\\
 s=\alpha/(2p),&1<p<2 .
 \end{cases}
\]
\end{proposition}
\begin{proof}
For $1<p<2$, Proposition~\ref{pr:weakinput} applies at $\sigma=\alpha/4$
by Proposition~\ref{th:small}, or directly by Theorem~A and
$\|f\|_2\leqslant\|J^{\alpha/4}f\|_2$. The resulting order is
$(2/p-1)\alpha/2+2(1-1/p)\alpha/4=\alpha/(2p)$.

For $p=1,\infty$ use Lemma~\ref{lem:kernel}. On $2^{-h-1}<|t|\leqslant2^{-h}$
with $0\leqslant h<j\alpha$ take $R=2^{j\alpha-h}$. Integrating
\eqref{eq:station} on $N|x|\leqslant CR$ and \eqref{eq:nonstat} outside
gives
\[
 \Big\|\sup_{|t|\leqslant1}|K^s_{j,t}|\Big\|_1
 \lesssim N^{-s}\Big(1+\sum_{0\leqslant h<j\alpha}2^{(j\alpha-h)/2}\Big)
 \lesssim N^{\alpha/2-s}.
\]
By \eqref{eq:kernelzero} and Young's inequality,
\[
 \|\mathcal M f\|_p
 \leqslant\sum_{j\geqslant0}\Big\|\sup_{|t|\leqslant1}|K^s_{j,t}|\Big\|_1\|J^sf\|_p
 \lesssim\Big(1+\sum_{j\geqslant1}2^{-j(s-\alpha/2)}\Big)\|J^sf\|_p.\qedhere
\]
\end{proof}
This proves sufficiency in \eqref{eq:max-range}, using \eqref{eq:full}
at $p=3$ and the contraction $J^{-\rho}$ for $\rho>0$.

\subsection{\texorpdfstring{Necessity in Theorem~\ref{th:max}}{Necessity in Theorem 1.2}}\label{subsec:nec}

By translation invariance and a finite covering by translates of $I$,
it suffices to test the weak $L^p$ bound on $(-1,1)$ for $p<\infty$
and the $L^\infty$ bound there for $p=\infty$.
We first compare fixed and variable times at $p=1$.
Put $s_1=\alpha/2$ and denote the kernel of $U_tJ^{-s_1}$ by $K_t$.
For $|t|\leqslant1$ and $m=0,1$,
\begin{equation}\label{eq:grad}
 |\partial_x^m K_t(x)|\lesssim
 \begin{cases}
 |x|^{-1-m/(1-\alpha)},&0<|x|\leqslant1,\\
 |x|^{-1-m-\alpha},& |x|>1.
 \end{cases}
\end{equation}
Use \eqref{eq:kernelzero} at low frequencies. For $|t|N^\alpha\leqslant1$
or $|x|>C|t|N^{\alpha-1}$, Lemma~\ref{lem:kernel} gives a total bound
\[
 \sum_{N=2,4,\ldots} N^{1+m-s_1}(1+N|x|)^{-4}
 \lesssim \min\{|x|^{s_1-1-m},|x|^{-4}\}.
\]
The remaining annuli require $|x|\leqslant C$. By \eqref{eq:station} their
contribution is bounded by a constant times
\[
 |t|^{-1/2}\sum_{N\leqslant (C|t|/|x|)^{1/(1-\alpha)}} N^{1-\alpha+m}
 \lesssim |t|^{1/2+m/(1-\alpha)}|x|^{-1-m/(1-\alpha)}.
\]

For $0<T\leqslant1/2$, $T\leqslant t\leqslant 2T$ and $0<|x|\leqslant1$,
write $\beta=\alpha/(1-\alpha)$, $\kappa=(1-\alpha)\alpha^\beta$ and
$c_\alpha=e^{-i\pi/4}\sqrt{\alpha/(2\pi(1-\alpha))}$. Then
\begin{equation}\label{eq:asym}
 K_t(x)=\frac{c_\alpha\sqrt t}{|x|}
 e^{i\kappa t^{1/(1-\alpha)}|x|^{-\beta}}
 +O_{\alpha,T}(|x|^{-1+\min(\beta,1/2)}).
\end{equation}
Put $e=\sgn(x)$, $N_*=(\alpha t/|x|)^{1/(1-\alpha)}$ and
$\Lambda=tN_*^\alpha$. For $\xi=N_*\eta$,
\[
 \begin{aligned}
 x\xi+t|\xi|^\alpha&=\Lambda\varphi(\eta),&
 \varphi(\eta)&=\alpha e\eta+|\eta|^\alpha,\\
 \varphi'(\eta)=0&\iff\eta=-e,&
 \varphi''(-e)&=-\alpha(1-\alpha).
 \end{aligned}
\]
Take a smooth cutoff $\zeta$ supported near $-e$ and equal to one there.
Set $A(\eta)=\zeta(\eta)(N_*^{-2}+\eta^2)^{-s_1/2}$.
All its derivatives are bounded uniformly as $x\to0$. Stationary phase gives
\[
 \frac{N_*^{1-s_1}}{2\pi}\int e^{i\Lambda\varphi(\eta)} A(\eta)\,d\eta
 = \frac{c_\alpha\sqrt t}{|x|}e^{i(1-\alpha)\Lambda}
   \big(1+O_\alpha(\Lambda^{-1}+N_*^{-2})\big),
 \quad \frac{N_*^{1-s_1}}{\sqrt\Lambda}=\frac{\alpha\sqrt t}{|x|}.
\]
Off this neighborhood the derivative in each unit annulus after dilation
has magnitude $\gtrsim tN^\alpha$.
Integration by parts gives a bounded remainder since
$\sum_{N\geqslant2}N^{1-s_1}(tN^\alpha)^{-B}\lesssim_T1$ for $B>1/\alpha$.

\begin{proposition}\label{prop:fixed}
The operators $U_tJ^{-s_1}$ extend to $L^1$ by convergence in measure, with
\[
 \sup_{|t|\leqslant1}\|U_tJ^{-s_1}g\|_{1,\infty}\lesssim_\alpha\|g\|_1.
\]
For each $0<|t|\leqslant1$ the bound into $L^1(-1,1)$ fails even on Schwartz data.
\end{proposition}
\begin{proof}
Take $0\leqslant\psi\in C_c^\infty(-1,1)$ with integral one,
$\psi_r=r^{-1}\psi(\cdot/r)$. For $t\ne0$, $K_{-t}=\overline{K_t}$,
\eqref{eq:asym} and Fatou's lemma give
\[
 \liminf_{r\downarrow0}\|K_t*\psi_r\|_{L^1(-1,1)}
 \geqslant\int_{0<|x|<1}|K_t(x)|\,dx=\infty .
\]
For the weak estimate we follow Fefferman \cite{Feff}.
The dyadic Calder\'on--Zygmund decomposition of $g\in L^1\cap L^2$
at height $\lambda$ gives $g=g_0+\sum_Q b_Q$ on disjoint bad intervals $Q$,
with $\supp b_Q\subset Q$ and
\[
 \|K_t*g_0\|_2^2\leqslant\|g_0\|_2^2\lesssim\lambda\|g\|_1,\qquad
 \|b_Q\|_1\lesssim\lambda |Q|,\qquad
 \lambda\sum_Q|Q|\leqslant\|g\|_1 .
\]
For $\ell=|Q|\leqslant1$ put $r=\ell^{1/(1-\alpha)}$, $a_Q=\psi_r*b_Q$.
By \eqref{eq:grad} and the mean value theorem,
\[
 \int_{(8Q)^c}|K_t*(b_Q-a_Q)|
 \lesssim\|b_Q\|_1 r\Big(1+\int_\ell^1 u^{-1-1/(1-\alpha)}\,du\Big)
 \lesssim\|b_Q\|_1 .
\]
For $\ell>1$ the last bound holds with $a_Q=0$ by integrability at infinity.

The kernel $G$ of $J^{-\alpha}$ satisfies
\[
 0\leqslant G(z)\lesssim\int_0^\infty u^{(\alpha-3)/2}e^{-u-z^2/(4u)}\,du
 \lesssim |z|^{\alpha-1}(1+|z|)^{-2}=:w(z)
\]
by the heat kernel formula and $u=z^2v$. Thus $\|G*\psi_r\|_\infty\lesssim
r^{\alpha-1}=1/\ell$. For a finite sum, Plancherel gives
\[
 \Big\|K_t*\sum_Q a_Q\Big\|_2^2
 =\sum_{Q,Q'}\langle G*a_Q,a_{Q'}\rangle .
\]
By symmetry fix $Q$ and take $|Q'|\leqslant\ell$.
For $Q'\subset22Q$ use this supremum bound. Otherwise the
distance between points of $3Q$ and $3Q'$ is comparable to the distance
between the centers. Disjointness gives, with $x_Q$ the center of $Q$,
\[
 \sum_{|Q'|\leqslant\ell}|\langle G*a_Q,a_{Q'}\rangle|
 \lesssim\lambda\|b_Q\|_1
 \left(\ell^{-1}\sum_{Q'\subset22Q}|Q'|+
 \sum_{Q'\not\subset22Q,\ |Q'|\leqslant\ell}\int_{Q'}w(y-x_Q)\,dy\right)
 \lesssim\lambda\|b_Q\|_1 .
\]
For any finite subfamily $\mathcal F$ put
$g_{\mathcal F}=g_0+\sum_{Q\in\mathcal F}b_Q$ and $\Omega=\bigcup_Q8Q$.
Chebyshev's inequality gives
\[
 \begin{aligned}
 |\{|K_t*g_{\mathcal F}|>3\lambda\}|
 &\leqslant |\Omega|+\lambda^{-1}\sum_{Q\in\mathcal F}
       \|K_t*(b_Q-a_Q)\|_{L^1(\Omega^c)}\\
 &\quad+\lambda^{-2}\Big(\|K_t*g_0\|_2^2+
       \Big\|K_t*\sum_{Q\in\mathcal F}a_Q\Big\|_2^2\Big)
 \lesssim\lambda^{-1}\|g\|_1 .
 \end{aligned}
\]
Pass to the limit in $L^2$, then extend by density in $L^1$.
\end{proof}

We use the following observation for all three divergence examples.
\begin{lemma}\label{lem:diagonal}
Set $a_k=4^{-k-1}$. For each $k\geqslant1$ and $\delta>0$, suppose there
are a real Schwartz function $P$ and a finite nonempty set
$\mathcal T\subset[a_k,2a_k]\cap\mathbb Q$ such that
\[
 \|P\|_2+\max_{1\leqslant i\leqslant k}\|P\|_{X_i}<\delta,\qquad
 \max_{t\in\mathcal T}|U_tP|\geqslant1\ \text{on }E\subset[-k,k].
\]
Here $X_i$ are Bessel potential spaces, and $|E\cap I|\geqslant c|I|-2^{-k}$
for every interval $I\subset[-k,k]$, with $c>0$ independent of $k,\delta$.
Then some real $f\in L^2\cap\bigcap_i X_i$ satisfies \eqref{eq:div}.
The assertion also holds with real parts in place of absolute values.
\end{lemma}
\begin{proof}
Starting with $f_0=0$, choose $A_k=k+2+\sup_{x,t}|U_tf_{k-1}(x)|<\infty$.
Take $P=P_k$, $E=E_k$ and $\mathcal T=\mathcal T_k$ with
\begin{equation}\label{eq:cost}
 \delta=2^{-k}A_k^{-1}\Big(1+\sum_{i<k}\#\mathcal T_i\Big)^{-1/2},
 \qquad f_k=f_{k-1}+A_kP_k .
\end{equation}
The limits in $L^2$ and each $X_i$ agree in $\mathscr S'$. By unitarity,
\[
 \sum_k\left\|\max_{t\in\mathcal T_k}|U_t(f-f_k)|\right\|_2^2
 \leqslant\sum_k\#\mathcal T_k\Big(\sum_{i>k}A_i\|P_i\|_2\Big)^2
 \leqslant\sum_k4^{-k}.
\]
For each bounded interval $I$, reverse Fatou gives
$|I\cap\limsup E_k|\geqslant\limsup_k|I\cap E_k|\geqslant c|I|$.
By the density theorem $\limsup E_k$ has full measure. Almost everywhere
the tails above tend to zero, while for $x\in E_k$ the choice of $A_k$ gives
\[
 \max_{t\in\mathcal T_k}|U_tf_k(x)|\geqslant
 A_k-\sup_{y,t}|U_tf_{k-1}(y)|\geqslant k+2.
\]
The same argument applies to real parts.
\end{proof}

\begin{proposition}\label{prop:one}
There is a real $f\in L^2\cap L^1_{\alpha/2}$ satisfying \eqref{eq:div}.
For $0<T<1/2$,
\[
 \sup_{0\ne g\in\mathscr S(\R)}
 \frac{\|\sup_{T<t<2T}|U_tg|\|_{L^{1,\infty}(-1,1)}}{\|J^{\alpha/2}g\|_1}=\infty .
\]
\end{proposition}
\begin{proof}
For integers $m\geqslant4$ and $N$ large let
\[
 h=N^{\alpha-1},\quad b=\tfrac14(\alpha T/(m+1))^{1/(1-\alpha)},\quad
 \widehat\rho_N(\xi)=\chi_0(\xi/(AN))-\chi_0(\xi/(bN)).
\]
By scaling, $\|\rho_N\|_1\leqslant2\|\mathcal F^{-1}\chi_0\|_1$.
Take $A=A_\alpha$ large and $bN>4$. For $y\in Y=[1/4,3/4]$, $|\ell|\leqslant m$
and $T\leqslant t\leqslant2T$ the critical frequency at $x=h(y-\ell)$
has modulus $N(\alpha t/|y-\ell|)^{1/(1-\alpha)}\in[4bN,AN/2]$.
Thus the cutoff equals one near it. For $K_{N,t}=U_tJ^{-s_1}\rho_N$ the proof
of \eqref{eq:asym} gives, uniformly for fixed $m,T$ as $N\to\infty$,
\begin{equation}\label{eq:oneas}
 hK_{N,t}(h(y-\ell))=
 \frac{c_\alpha\sqrt t}{|y-\ell|}\exp\!\big(iu|y-\ell|^{-\beta}\big)+o(1),
 \qquad u=\kappa t^{1/(1-\alpha)}N^\alpha .
\end{equation}
The dyadic symbol bounds are uniform in both cutoffs. The proof of
\eqref{eq:grad} therefore gives
\begin{equation}\label{eq:onesize}
 |K_{N,t}(x)|\lesssim_\alpha |x|^{-1}\qquad(x\ne0).
\end{equation}
For every contributing
annulus $M\geqslant bN/2$ we have $tM^{\alpha-1}\lesssim_\alpha mh$.
Summing \eqref{eq:onesize} up to $C_\alpha m$ and using \eqref{eq:nonstat} beyond it gives
\begin{equation}\label{eq:onetail}
 h\sum_{|\ell|>m}|K_{N,t}(h(y-\ell))|
 \lesssim_\alpha 1+h\sum_{M\geqslant bN/2} M^{1-s_1}
 \sum_{\ell\geqslant1}(1+Mh\ell)^{-2}
 \lesssim_\alpha 1+(bN)^{-s_1}.
\end{equation}

Fix $y\in Y$. As $t$ ranges over $(T,2T)$, $u$ in \eqref{eq:oneas}
ranges over an interval $I_N$ of length $\asymp_{\alpha,T}N^\alpha$.
Let $u_N$ be its midpoint and write
\[
 z(v)=\big(e^{iv|y-\ell|^{-\beta}}\big)_{|\ell|\leqslant m}\in\mathbb T^{2m+1}.
\]
By compactness of the torus, finitely many points $z(v_1),\ldots,z(v_M)$
form a $1/2$-net for $z(\R)$ in the supremum norm. For $N$ so large
that $|I_N|>2\max_j|v_j|$, choose $j$ with
$\|z(u_N)-z(v_j)\|_\infty\leqslant1/2$. Then
\[
 u=u_N-v_j\in I_N,\qquad
 |e^{iu|y-\ell|^{-\beta}}-1|\leqslant1/2\qquad(|\ell|\leqslant m).
\]
Since $\operatorname{Re}w=1-|w-1|^2/2$ for $|w|=1$, we can perturb
$t$ to a rational time in $(T,2T)$ so that the corresponding $u$ satisfies
\begin{equation}\label{eq:alignment}
 \cos(u|y-\ell|^{-\beta})>3/4\qquad (|\ell|\leqslant m).
\end{equation}
Let $Y_N$ be the set of $y\in Y$ admitting such a rational time.
Then $\ind_{Y_N}\to\ind_Y$ pointwise and $|Y_N|\to|Y|$.

Fix $j\geqslant1$, $\mathcal I=\{n\in\Z:|hn|\leqslant j+2\}$, and set
\begin{equation}\label{eq:lattice}
 F=hJ^{-s_1}\sum_{n\in\mathcal I}\rho_N(\cdot-hn),\qquad
 \|J^{s_1}F\|_1+\|F\|_2^2\lesssim_\alpha j .
\end{equation}
Indeed $\|\rho_N\|_1\lesssim1$ and $h\#\mathcal I\lesssim j$. For the second bound,
$|S(\xi)|^2=|\sum_{n\in\mathcal I}e^{-ihn\xi}|^2$ has mean $\#\mathcal I$ over
each period $2\pi/h$. Plancherel and monotonicity of the weight give
\[
 \|F\|_2^2\lesssim h^2\int_0^{2AN}\langle\xi\rangle^{-\alpha}|S(\xi)|^2\,d\xi
 \lesssim h\#\mathcal I\left(1+h\int_0^{2AN}\langle u\rangle^{-\alpha}\,du\right)
 \lesssim_\alpha j.
\]

When $h(m+1)<1$, every cell meeting $[-j,j]$ has all $2m+1$ required
neighbors in the sum. For $x=h(n+y)$ in such a cell with $y\in Y_N$,
rotate by $e^{-i\arg c_\alpha}$ and use \eqref{eq:oneas}--\eqref{eq:alignment} to get
\[
 |U_tF(x)|\geqslant c\sqrt T\sum_{|\ell|\leqslant m}|y-\ell|^{-1}
 -C_\alpha-o(1)\geqslant c'\sqrt T\log m-C_\alpha-o(1).
\]
Given $L>0$, choose $m$ and then $N$ so this exceeds $L$ and
$|Y_N|\geqslant1/4$. By continuity from below we may keep a finite set $\mathcal T$ of rational
times at a cost of at most $\eps$ in measure on $[-j,j]$. Counting whole cells in $I\subset[-j,j]$ gives
\[
 E=\{x\in[-j,j]:\max_{t\in\mathcal T}|U_tF(x)|>L\},\qquad
 |I\cap E|\geqslant (|I|-2h)/4-\eps .
\]
For $j=1$ this contradicts the weak bound as $L\to\infty$. For divergence apply
Lemma~\ref{lem:diagonal} to $P=F/L$ with $X_i=L^1_{s_1}$,
\[
 j=k,\qquad T=a_k,\qquad h,\eps<2^{-k-1},\qquad
 \|P\|_2+\|J^{s_1}P\|_1\lesssim_\alpha k/L .
\]
At each rational time the limits agree by Proposition~\ref{prop:fixed}
and unitarity.
\end{proof}

For the next two constructions fix $L\geqslant1$, $0<a<1/4$ and take $N$ large.
Write $R=aN^\alpha$, $v=\alpha N^{\alpha-1}$ and $h=\lambda/N$ with
$\lambda=R^{1/3}$ or $\sqrt R$. Fix $0\leqslant\chi\in C_c^\infty(-\delta,\delta)$
of integral one, where $\delta$ is small in terms of $\alpha$. For
$g_X(x)=e^{iN(x-X)}\int e^{i(x-X)\eta/h}\chi(\eta)\,d\eta$ we have
\begin{equation}\label{eq:packetevol}
 \begin{aligned}
 U_{t-\sigma}g_X(x)
 &=e^{i[N(x-X)+(t-\sigma)N^\alpha]}
 \int e^{i(B\eta+CP_\lambda(\eta))}\chi(\eta)\,d\eta,\\
 B&=(x+vt-Y)/h,\quad Y=X+v\sigma,\quad C=(t-\sigma)N^\alpha/\lambda^2,\\
 P_\lambda(\eta)&=\lambda^2\big[(1+\eta/\lambda)^\alpha-1-\alpha\eta/\lambda\big].
 \end{aligned}
\end{equation}
On $\supp\chi$, $|P_\lambda|\lesssim_\alpha\eta^2$,
$|P_\lambda''|\asymp_\alpha1$ and all derivatives are uniformly bounded.
For fixed $s$ the amplitude retains uniform derivative bounds after
inserting $N^{-s}\langle N+\eta/h\rangle^s$. Van der Corput and integration
by parts give
\[
 N^{-s}|J^sU_{t-\sigma}g_X(x)|
 \lesssim_{\alpha,s,m}
 \begin{cases}
 (1+|C|)^{-1/2} &\text{for all } B,\\
 |B|^{-m} &\text{if } |B|\geqslant C_\alpha(1+|C|).
 \end{cases}
\]
For $|x-X|\leqslant2\lambda^2/N$, choose
\begin{equation}\label{eq:phaseshift}
 t=\sigma-(x-X)/v+\Delta N^{-\alpha},\qquad
 |\Delta|\leqslant\pi,\quad (1-1/\alpha)N(x-X)+\Delta\in2\pi\Z .
\end{equation}
Then $|B|\leqslant\pi\alpha/\lambda$, $|C|\leqslant2/\alpha+\pi/\lambda^2$,
so $\operatorname{Re}U_{t-\sigma}g_X(x)>9/10$ by our choice of $\delta$.

\begin{proposition}\label{prop:div}
There exists a real $f$ with $J^{\alpha/6}f\in L^2\cap L^\infty$ such that
\[
 \limsup_{t\downarrow0,\ t\in\mathbb Q}\operatorname{Re}U_tf(x)=+\infty
 \qquad\text{for almost every }x\in\R .
\]
For $2\leqslant p\leqslant\infty$, $s\leqslant\alpha/6$ and $0<q<\infty$ the bound
$\mathcal M:L_s^p\to L^{q,\infty}(-1,1)$ fails even on real Schwartz data.
\end{proposition}

\begin{proof}
Fix $n\geqslant1$, $0<\eps<1$, and use $\lambda=R^{1/3}$, $r=h\lambda$.
Put
\[
 E_0=[-L,L],\quad T_0=3a/2,\quad S_0=0,\quad N_0=1,\qquad
 Z_j=J^{\alpha/6}S_j,\quad A=C_*a^{-1/6}\sqrt{n(L+1)/\eps}.
\]
Here $C_*$ depends only on $\alpha$. At step $j$ choose $N=N_j\geqslant16N_{j-1}$
after splitting
\[
 E_{j-1}\cap\{|Z_{j-1}|\leqslant A\}
   =\bigcup_{\nu=1}^M I_\nu,\qquad T_{j-1}|_{I_\nu}=\text{constant}
\]
up to endpoints. The intervals have disjoint interiors. There are finitely
many since $T_{j-1}$ is constant on finitely many pieces and
$|Z_{j-1}|^2-A^2$ is real analytic with limit $-A^2$ at infinity.
If $M=0$, set $G_j=0$, $S_j=S_{j-1}$ and $E_j=\varnothing$ from this step on.

Trim $10av$ from both ends of each interval and fill the remainder by consecutive
children of length $r$, with centers $X_i$ and parent times $\sigma_i$.
Discard intervals too short for a child. For the union $E_j$ of all children,
\[
 |E_{j-1}\setminus(E_j\cup\{|Z_{j-1}|>A\})|
 \leqslant M(20av+r)<\eps 2^{-j-1}
\]
once $N$ is large. Since $av/r=\alpha\lambda$ and $\sigma_i\in[a,2a]$,
each $Y_i=X_i+v\sigma_i$ lies in the same parent as $X_i$ and
\[
 |Y_i-Y_k|\geqslant
 \begin{cases}
 r &\text{in the same parent},\\
 19av &\text{in different parents}
 \end{cases}\qquad(i\ne k).
\]

Put $F_j=\sum_i U_{-\sigma_i}g_{X_i}$, $G_j=F_j+\overline{F_j}$ and
$S_j=S_{j-1}+G_j$. For $t=0$ or $-2a\leqslant t\leqslant-a$, $|C|\asymp\lambda$.
Use the second derivative bound in \eqref{eq:packetevol} within $O_\alpha(r)$
of the center and ten integrations by parts outside. This gives
\[
 |U_{t-\sigma_i}g_{X_i}(x)|\lesssim_\alpha
 R^{-1/6}(1+|x+vt-Y_i|/r)^{-8}.
\]
At zero we may insert $N^{-\alpha/6}J^{\alpha/6}$ on the left. By separation,
\begin{equation}\label{eq:packetinput}
 |J^{\alpha/6}G_j(x)|\lesssim_\alpha a^{-1/6}\sum_i(1+|x-Y_i|/r)^{-8}
 \lesssim_\alpha a^{-1/6}(1+\dist(x,[-L,L]))^{-3}.
\end{equation}
Uniform continuity of $Z_{j-1}$ gives a $\rho>0$ independent of $N$ such that
$|Z_{j-1}(x)|>A+1$ implies $|x-Y_i|\geqslant\rho$ for all $i$.
By $r$-separation the sum in \eqref{eq:packetinput} is then
$O((1+\rho/r)^{-7})$. Increasing $N$ gives
\begin{equation}\label{eq:stopsmall}
 |Z_j(x)-Z_{j-1}(x)|\leqslant2^{-j}
 \qquad\text{on }\{|Z_{j-1}|>A+1\}.
\end{equation}

For $x$ in child $i$ take \eqref{eq:phaseshift} with $X=X_i$, $\sigma=\sigma_i$.
As $S_{j-1}$ is fixed, we may require
\[
 |t-\sigma_i|\lesssim_\alpha a/\lambda,\qquad
 |t-\sigma_i|<a2^{-j-4},\qquad
 |t-\sigma_i|\,\sup_{y,u}|\partial_u U_uS_{j-1}(y)|<2^{-j-5}.
\]
For every other child $k$, the coefficients in \eqref{eq:packetevol} satisfy
\[
 \begin{array}{c|cc}
 & |B_k| & |C_k|\\ \hline
 \text{same parent}&\gtrsim \lambda&\lesssim_\alpha1\\
 \text{different parents}&\gtrsim_\alpha\lambda^2&\lesssim\lambda .
 \end{array}
\]
The $B_k$ are $\lambda$-separated. Four integrations by parts for the other
children and the negative time estimate for the conjugate give
\[
 \sum_{k\ne i}|U_{t-\sigma_k}g_{X_k}(x)|
 \lesssim_\alpha\sum_{l\geqslant1}(l\lambda)^{-4},
 \qquad |U_t\overline{F_j}(x)|=|U_{-t}F_j(x)|\lesssim_\alpha R^{-1/6}.
\]
Consequently $\operatorname{Re}U_tG_j>3/4$ for $N$ large.

On each closed child, continuity gives an open cover with a rational time
on each member. Take a finite subcover by intervals and subdivide at the
endpoints to obtain a piecewise constant $T_j$ satisfying
\[
 |T_j-T_{j-1}|\leqslant a2^{-j-3},\qquad
 \operatorname{Re}(U_{T_j}S_j-U_{T_{j-1}}S_{j-1})\geqslant1/2-2^{-j-4}.
\]
The increments keep all times within $a/8$ of $3a/2$.

The annuli $N_j/2\leqslant|\xi|\leqslant2N_j$ are disjoint.
By \eqref{eq:packetinput} and $N_{j+1}\geqslant16N_j$,
\[
 \|Z_n\|_2^2=\sum_{j=1}^n\|J^{\alpha/6}G_j\|_2^2
 \lesssim_\alpha na^{-1/3}(L+1),\qquad
 Z_j=\chi_0(D/(2N_j))Z_n .
\]
The projection kernels are bounded by $C N_j(1+N_j|x|)^{-2}$.
With $M_{\rm HL}$ the Hardy--Littlewood maximal operator,
\[
 \left|\left\{\max_{j\leqslant n}|Z_j|>A\right\}\right|
 \lesssim A^{-2}\|M_{\rm HL}Z_n\|_2^2
 \lesssim_\alpha A^{-2}na^{-1/3}(L+1)\leqslant\eps/2
\]
for $C_*$ large. Adding the trimming losses and summing the increments gives
\begin{equation}\label{eq:foc}
 |[-L,L]\setminus E_n|\leqslant\eps,\qquad
 \operatorname{Re} U_{T_n(x)}S_n(x)\geqslant n/3\quad(x\in E_n).
\end{equation}
For fixed $x$ let $j<n$ be the last index with $|Z_j(x)|\leqslant A+1$.
By \eqref{eq:packetinput} at $j+1$ and \eqref{eq:stopsmall} thereafter,
\[
 |Z_n(x)|\leqslant A+1+C_\alpha a^{-1/6}+\sum_{i=j+2}^n2^{-i}
 \leqslant A+2+C_\alpha a^{-1/6}.
\]
Consequently
\begin{equation}\label{eq:price}
 P=3S_n/n,\qquad
 \|J^{\alpha/6}P\|_2+\|J^{\alpha/6}P\|_\infty
 \lesssim_\alpha a^{-1/6}\sqrt{(L+1)/(n\eps)} .
\end{equation}
For $L=1$, $\eps=1/2$ and fixed $a$, interpolation and \eqref{eq:foc}
give the claimed failure as $n\to\infty$. Lower orders follow by contraction
of $J^{-\rho}$ for $\rho>0$ from the heat kernel formula.
For divergence take $L=k$, $a=a_k$, $\eps=2^{-k}$ in
Lemma~\ref{lem:diagonal}, alternating $X_i=L^2_{\alpha/6}$ and
$X_i=L^\infty_{\alpha/6}$, and choose $n$ by \eqref{eq:price}.
\end{proof}

For $\supp\widehat F\subset\{N/2\leqslant|\xi|\leqslant2N\}$ we use
$\|J^s F\|_p\lesssim_s N^s\|F\|_p$ for $N\geqslant1$. After dilation,
$(N^{-2}+\xi^2)^{s/2}$ times a smooth cutoff to a slightly larger annulus
has uniformly integrable inverse transform by two integrations by parts.

\begin{proposition}\label{prop:packetdiv}
For $1<p<3$ put $s_-=\alpha/(2p)$. The weak $L^p$ bound on $(-1,1)$ for
real Schwartz data requires $s\geqslant s_-$. There is a real function
$f\in L^2\cap\bigcap_{s<s_-}L_s^p$ such that
\[
 \limsup_{t\downarrow0,\ t\in\mathbb Q}\operatorname{Re}U_tf(x)=+\infty
 \qquad\text{for almost every }x\in\R.
\]
\end{proposition}
\begin{proof}
Take $\lambda=\sqrt R$ and $\sigma=0$ in \eqref{eq:packetevol}.
Choose $d=4av$ and use the cells $[Y_i-d,Y_i]\subset[-L,L]$ with
$Y_i=i\,d$, $i\in\Z$. Put
\[
 F=\sum_i g_{Y_i},\qquad P=F+\overline F,\qquad
 E=\bigcup_i[Y_i-7d/16,Y_i-5d/16].
\]
Each complete cell contributes $d/8$, so $|E\cap I|\geqslant(|I|-2d)/8$
for every interval $I\subset[-L,L]$. Since $d/h=4\alpha\sqrt R$,
\[
 \Big\|\sum_i|g_{Y_i}|\Big\|_\infty\lesssim1,\qquad
 \sum_i\|g_{Y_i}\|_1\lesssim Lh/d\lesssim_\alpha LR^{-1/2}.
\]
Interpolation and the annular bound give
\begin{equation}\label{eq:transprice}
 \|P\|_2\lesssim L^{1/2}R^{-1/4},\qquad
 \|J^sP\|_p\lesssim_s L^{1/p}a^{-1/(2p)}N^{s-s_-}.
\end{equation}
For $x$ in the $i$th component of $E$,
\[
 \frac{Y_i-x}{v}\in[5a/4,7a/4],\qquad
 |x-Y_i|\leqslant\tfrac74\alpha\lambda^2/N.
\]
By \eqref{eq:phaseshift} with $X=Y_i$ there is $t\in(a,2a)$ such that
$\operatorname{Re}U_tg_{Y_i}(x)>9/10$. The two signs of time give
\[
 x+vt=Y_i+O_\alpha(N^{-1}),\qquad
 \frac{Y_i-(x-vt)}{d}\in[5/8,7/8]+O_\alpha(R^{-1}).
\]
Thus $\dist(x-vt,d\Z)\geqslant d/16$ for large $N$. Since $|C|\leqslant2$,
two integrations by parts in \eqref{eq:packetevol} give
\[
 \sum_{k\ne i}|U_tg_{Y_k}(x)|+|U_t\overline F(x)|
 \lesssim_\alpha \sum_{l\geqslant1}\big(h/(ld)\big)^2
 \lesssim_\alpha R^{-1}.
\]
By compactness there is a finite $\mathcal T\subset(a,2a)\cap\mathbb Q$ with
\begin{equation}\label{eq:transout}
 \max_{t\in\mathcal T}\operatorname{Re}U_tP(x)\geqslant1/2
 \quad (x\in E).
\end{equation}
At $L=1$ and fixed $a$ the weak estimate forces $1\lesssim N^{s-s_-}$.
Take $L=k$, $a=a_k$ and choose $N$ so large that $d/4<2^{-k}$ and
both norms in \eqref{eq:transprice} are sufficiently small at $s=s_--1/k$.
Apply Lemma~\ref{lem:diagonal}
to $2P$ with $X_i=L^p_{s_--1/i}$. Contraction of negative powers of $J$
gives every $s<s_-$.
\end{proof}

Let $3<p<\infty$, $\psi(0)=1$ and $\widehat\psi\in C_c^\infty(1,2)$.
For $H=U_{-1/2}[\psi(N\,\cdot)]$ and $d=N^{\alpha-1}$, the phase
$Nx\eta-N^\alpha\eta^\alpha/2$ has second derivative of size $N^\alpha$
and first derivative of size $N|x|$ for $|x|>C_\alpha d$.
Van der Corput and three integrations by parts therefore yield
\[
 |H(x)|\lesssim N^{-\alpha/2}(1+|x|/d)^{-2},\qquad
 |U_{1/2}\overline H(x)|=|U_{-1}[\psi(N\,\cdot)](x)|\lesssim N^{-\alpha/2}.
\]
On $|x|\leqslant c/N$, $\operatorname{Re}U_{1/2}H(x)=\operatorname{Re}\psi(Nx)\geqslant3/4$.
With $P=H+\overline H$ the weak estimate implies
\[
 N^{-1/p}\lesssim\|\mathcal MP\|_{L^{p,\infty}(-1,1)}
 \lesssim\|J^sP\|_p\lesssim N^{s-\alpha/2}d^{1/p},
 \qquad s\geqslant\alpha(1/2-1/p).
\]
For $p=\infty$ a local bound at $s=s_1$ would imply, by continuity
on Schwartz data at the origin, $|\langle K_{1/2},g\rangle|
\lesssim\|g\|_\infty$ for every $g\in C_c^\infty(-1,1)$, since the kernel
is even. This would make $K_{1/2}$ a finite measure there, contrary to
\eqref{eq:asym}.

Together with Propositions~\ref{prop:one}, \ref{prop:div} and~\ref{prop:packetdiv}
and Sobolev inclusion this proves necessity in \eqref{eq:max-range}.

\section{\texorpdfstring{Proof of Theorem~\ref{th:ae}}{Proof of Theorem 1.1}}\label{sec:ae}

Assume \eqref{eq:ae-range}. Put $g=J^sf$ and $\mathcal C=C([-1,1])$.
For $1\leqslant p\leqslant3$, sufficiency follows directly from
Theorem~\ref{th:max} and density. Indeed, the map $g\mapsto U_\cdot J^{-s}g$
extends to a bounded operator
\[
 V:L^p(\R)\longrightarrow L^p(\R;\mathcal C),\qquad
 (Vg)(\cdot,0)=J^{-s}g .
\]
This gives \eqref{eq:ae} with $u=Vg$.

Let $I$ be a bounded interval and $q=\min(p,3)$. To obtain
\begin{equation}\label{eq:localconv}
 \|\mathcal M f\|_{L^q(I)}\lesssim_{\alpha,p,s,|I|}\|g\|_p
\end{equation}
it remains to consider $3<p\leqslant\infty$. Put
\[
 I^*=\{y:\dist(y,I)<2\},\qquad h=g\ind_{I^*},\qquad k=g-h .
\]
Since $s>\alpha/6$, the case $p=3$ gives
\[
 \|Vh\|_{L^3(\R;\mathcal C)}
 \lesssim \|h\|_3\leqslant (|I|+4)^{1/3-1/p}\|g\|_p .
\]
For $|z|\geqslant2$, Lemma~\ref{lem:kernel} and \eqref{eq:kernelzero} give
\begin{equation}\label{eq:away}
 \sum_{j\geqslant0}\sup_{|t|\leqslant1}|K^s_{j,t}(z)|
 \lesssim |z|^{-1-\alpha}
 +\sum_{N=2,4,\ldots} N^{1-s}(N|z|)^{-3}
 \lesssim |z|^{-1-\alpha}.
\end{equation}
Indeed $N^{\alpha-1}\to0$, so \eqref{eq:nonstat} applies on all sufficiently
high annuli when $|t|N^\alpha>1$. The remaining annular kernels satisfy
the same decay bound by integration by parts. Thus for $x\in I$,
\[
 \sum_{j\geqslant0}\|K^s_{j,\cdot}*k(x)\|_{\mathcal C}
 \lesssim\int_{|z|\geqslant2}|z|^{-1-\alpha}|g(x-z)|\,dz
 \lesssim_{\alpha,p}\|g\|_p.
\]
The tail from $N>2^m$ is $O(2^{-m(2+s)}\|g\|_p)$ uniformly on $I$.
This gives \eqref{eq:localconv} with
\[
 u=Vh+\sum_{j\geqslant0}K^s_{j,\cdot}*k\quad\text{on }I .
\]

We verify the assertion about smooth truncations for all $p$.
When $p\leqslant3$ take $h=g$ and $k=0$. Write
$\rho=\mathcal F^{-1}\chi_0$ and $\rho_m(x)=2^m\rho(2^mx)$. By density in
$L^q$ for $h$ and the kernel formula for $k$,
\[
 U_t\chi_0(2^{-m}D)f
 =\rho_m*(Vh)(\cdot,t)+\sum_{j=0}^m K^s_{j,t}*k .
\]
Since $\int\rho=1$ and $\rho$ is Schwartz,
\[
 \sup_{m\geqslant0}\|\rho_m*Vh\|_{\mathcal C}
 \lesssim M_{\rm HL}(\|Vh\|_{\mathcal C}).
\]
Young's inequality and density give convergence of the convolutions in
$L^q(\R;\mathcal C)$. The weak $(q,q)$ maximal inequality gives almost
everywhere convergence by approximation with continuous compactly supported
functions. Together with \eqref{eq:away} this yields
\[
 U_\cdot\chi_0(2^{-m}D)f\longrightarrow u
 \quad\text{in }L^q(I;\mathcal C)\text{ and in }\mathcal C
 \text{ for almost every }x\in I .
\]
Taking $I=(-n,n)$ gives a common limit $u$ on $\R$ with
$\mathcal M f(x)=\|u(x,\cdot)\|_{\mathcal C}$ almost everywhere.

Let $\varphi\in\mathscr S(\R)$ and $w_t=J^{-s}U_{-t}\varphi$.
By \eqref{eq:kernelzero} the low frequency part of $w_t$ is
$O_\varphi((1+|x|)^{-1-\alpha})$, and the high frequency part is Schwartz.
Hence $w_t\in L^1\cap C_0$ and $\rho_m*w_t\to w_t$ in $L^{p'}$,
including $p'=\infty$. The preceding bounds on unit intervals
are uniform in the interval and in $m$. Since
$\sum_{\ell\in\Z}\sup_{[\ell,\ell+1]}|\varphi|<\infty$, for every $|t|\leqslant1$
we obtain
\begin{equation}\label{eq:reptest}
 \langle u(\cdot,t),\varphi\rangle
 =\lim_m\langle U_t\chi_0(2^{-m}D)f,\varphi\rangle
 =\lim_m\langle g,\rho_m*w_t\rangle
 =\langle g,w_t\rangle .
\end{equation}
In particular $u(\cdot,0)=f$ almost everywhere. Continuity in $t$ gives
\eqref{eq:ae}.

Conversely, Propositions~\ref{prop:one}, \ref{prop:div} and~\ref{prop:packetdiv}
give \eqref{eq:div} outside \eqref{eq:ae-range}. Every representative agrees
with the $L^2$ solution at all rational times off a single null set.
The examples at $s=0$ also belong to $L_s^p$ for $s<0$.\qed

\section*{Declaration of AI use}
During the preparation of this manuscript, the authors used OpenAI Codex (GPT-6) to help perform mathematical computations, develop and check proofs, and draft and edit the text. The authors take full responsibility for the mathematical arguments and the final content of the manuscript.

\section*{Acknowledgments}
J.~Chen and D.~Fan were partially supported by the National Key R\&D Program of China under Grant No.~2022YFA1005703.
Additional support was provided by the National Natural Science Foundation of China under Grant No.~12571109 (J.~Chen and D.~Fan) and Grant No.~12371105 (D.~Fan).

\end{document}